\documentclass[11pt,reqno,twoside]{amsart}
\usepackage{amsmath,amssymb}
\IfFileExists{lmodern.sty}{%
  \usepackage[T1]{fontenc}
  \usepackage{lmodern}
}{}
\usepackage[letterpaper,textwidth=6.35in,textheight=9.065in,
  headheight=14pt,headsep=16pt,centering]{geometry}
\IfFileExists{microtype.sty}{\usepackage[expansion=false]{microtype}}{}
\usepackage[unicode,hidelinks,bookmarksnumbered]{hyperref}
\hypersetup{pdftitle={Brunn-Minkowski inequalities and rigidity for real k-Hessian capacity and its renormalized radius},
 pdfauthor={Rubin Zhang, Ning Zhang, and Baocheng Zhu},
 pdfsubject={Convex geometry and nonlinear elliptic equations}}

\newtheorem{theorem}{Theorem}[section]
\newtheorem{lemma}[theorem]{Lemma}
\newtheorem{proposition}[theorem]{Proposition}
\newtheorem{corollary}[theorem]{Corollary}
\theoremstyle{remark}
\newtheorem{remark}[theorem]{Remark}
\newtheorem*{shortremark}{Remark}
\numberwithin{equation}{section}

\newcommand{\R}{\mathbb R}
\newcommand{\Sph}{\mathbb S^{n-1}}
\newcommand{\e}{\varepsilon}
\newcommand{\dist}{\operatorname{dist}}
\newcommand{\tr}{\operatorname{tr}}
\newcommand{\diag}{\operatorname{diag}}
\newcommand{\Sym}{\operatorname{Sym}}
\newcommand{\dd}{\,\mathrm d}
\newcommand{\G}{\Gamma_k}

\newcommand{\HessCap}{\mathcal C}
\newcommand{\av}[1]{\langle #1\rangle}
\newcommand{\LA}{\mathcal L}

\allowdisplaybreaks[1]
\title[Brunn--Minkowski inequalities for Hessian capacity]
{Brunn--Minkowski inequalities and rigidity for\\
real~$k$-Hessian capacity and its renormalized radius}
\author{Rubin Zhang}
\address{School of Mathematics and Statistics, Huazhong University of Science and
Technology, 1037 Luoyu Road, Wuhan, Hubei 430074, China\newline
Department of Mathematical and Statistical Sciences, University of Alberta,
Edmonton AB, T6G~2G1, Canada}
\email{\href{mailto:rbzhang3@163.com}{rbzhang3@163.com}}

\author[Ning Zhang]{Ning Zhang$^{*}$}
\thanks{$^{*}$Ning Zhang is the corresponding author
(\href{mailto:nzhang2@hust.edu.cn}{\texttt{nzhang2@hust.edu.cn}})}
\address{School of Mathematics and Statistics, Huazhong University of Science and
Technology, 1037 Luoyu Road, Wuhan, Hubei 430074, China}
\email{\href{mailto:nzhang2@hust.edu.cn}{nzhang2@hust.edu.cn}}

\author{Baocheng Zhu}
\address{School of Mathematics and Statistics, Shaanxi Normal University,
Xi'an, 710119, China}
\email{\href{mailto:bczhu@snnu.edu.cn}{bczhu@snnu.edu.cn}}

\date{}
\subjclass[2020]{Primary 52A40, 35J70. Secondary 31B15, 35B65}
\keywords{Hessian capacity, Brunn--Minkowski inequality, rigidity, exterior problems, level sets}
\begin{document}

\begin{abstract}
Let $\HessCap_k$ denote the absolute real $k$-Hessian capacity. For $1\le k<n/2$,
we prove that $\HessCap_k^{1/(n-2k)}$ is concave under Minkowski addition
on the class of nonempty compact convex sets in $\R^n$. For $n/2\le k<n$,
the absolute capacity vanishes. We construct a renormalized radius from
relative capacity and prove its concavity on convex bodies. In both
inequalities, two convex bodies attain equality at a fixed weight in
$(0,1)$ if and only if they are homothetic. We prove rigidity by tracing
contact at a single level near infinity back to the initial bodies along
directions in which both have a unique support point. For $1\le k<n$,
strict convexity of the body suffices for smoothness of its exterior
potential and positivity of all principal curvatures of its positive
level hypersurfaces. No boundary regularity is required. For $1\le k\le n$,
solutions of the normalized homogeneous exterior problem have convex
sublevel sets.
\end{abstract}
\maketitle
\vspace{-\baselineskip}

\section{Introduction and main results}\label{sec:intro}

Let $n\ge2$. A convex body is a compact convex subset of $\R^n$ with
nonempty interior. Given a convex body $K$, we consider the exterior problem
\begin{equation}\label{eq:ext}
 \sigma_k(D^2u)=0\quad\text{in }\R^n\setminus K,\qquad
 u|_K=0,\qquad u>0\quad\text{in }\R^n\setminus K .
\end{equation}
Here $\sigma_k$ is the unnormalized $k$th elementary symmetric function of
the eigenvalues. We use the admissible branch of Section~\ref{sec:branch}.
For $u\in C(\R^n)$ write $K(t)=\{u\le t\}$. We specify the behavior of $u$
at infinity, uniformly in direction, and the interval $I_k$ of positive
levels by
\begin{equation}\label{eq:infty}
\begin{array}{ccl}
 2k<n & u<1,\quad u(x)\to1 & I_k=(0,1),\\[1pt]
 2k=n & u(x)=\log|x|+O(1) & I_k=(0,\infty),\\[1pt]
 2k>n & u(x)=|x|^{2-n/k}+O(1) & I_k=(0,\infty).
\end{array}
\end{equation}

\begin{theorem}\label{th:level}
Let $1\le k\le n$. If $u$ is an admissible viscosity solution of \eqref{eq:ext} satisfying
\eqref{eq:infty}, then for each $t\in I_k$ the set $K(t)$ is a convex body. Equivalently, for
$x,y\in\R^n$ and $\lambda\in[0,1]$,
\begin{equation}\label{eq:qc}
 u((1-\lambda)x+\lambda y)\le\max\{u(x),u(y)\}.
\end{equation}
\end{theorem}

Solutions of $\sigma_k(D^2u)=1$ can have nonconvex sublevel sets
both in convex rings~\cite[Theorem 1.3]{wx} and in exterior domains
when the solution grows quadratically at infinity~\cite[Theorems 1.3 and 1.4]{www}.

Fix $0<\theta<1$ and write $\av{a_i}=(1-\theta)a_0+\theta a_1$ and
$K_\theta=\av{K_i}$. For convex bodies $K_0,K_1$ and $1\le k<n$,
Proposition~\ref{prop:ext} establishes the inclusion
\begin{equation}\label{eq:layer}
 \av{K_i(t)}\subseteq K_\theta(t),\qquad t\in I_k .
\end{equation}

\begin{theorem}\label{th:bm}
Let $1\le k<n/2$. For nonempty compact convex sets $K_0,K_1\subset\R^n$
and $0<\theta<1$, the capacity $\HessCap_k$ in \eqref{eq:capacity} satisfies
\begin{equation}\label{eq:bm}
 \HessCap_k(K_\theta)^{1/(n-2k)}
 \ge (1-\theta)\HessCap_k(K_0)^{1/(n-2k)}
       +\theta\HessCap_k(K_1)^{1/(n-2k)} .
\end{equation}
If $K_0,K_1$ both have nonempty interior, equality holds if and only if $K_1=cK_0+b_0$ for some $c>0$
and $b_0\in\R^n$.
\end{theorem}

The characterization of equality can fail for sets with empty interior.
Take $K_0=\{0\}$ and $K_1=\overline B_1$. Monotonicity and the ball formula
\eqref{eq:ball} imply $\HessCap_k(K_0)<\infty$. Since $2K_0=K_0$ and the degree
of homogeneity $q=n-2k$ is positive, $\HessCap_k(K_0)=0$. Thus $K_\theta=\theta K_1$
attains equality in \eqref{eq:bm} for every $\theta\in(0,1)$, although the
sets are not homothetic.

When $n/2\le k<n$, every compact set has zero absolute capacity. To
recover a length scale, we use the relative capacity $C_R(K)$ in $B_R$
defined in \eqref{eq:capacity}. For the increasing radial profile $G$ and
the constant $c_{n,k}$ of Section~\ref{sec:branch}, put
\[
 A_R(K)=\big(c_{n,k}/C_R(K)\big)^{1/k},\qquad M_R(K)=G(R)-A_R(K).
\]
The normalization is chosen so that $M_R(\overline B_s)=G(s)$ for $R>s$.
Thus $G^{-1}(M_R(K))$, whenever defined, is the radius of the concentric
ball of the same relative capacity as $K$.

\begin{theorem}\label{th:renorm}
Let $n/2\le k<n$. For every convex body $K$ the limit
$M(K)=\lim_{R\to\infty}M_R(K)$ exists and $\mathcal R(K)=G^{-1}(M(K))$
is positive, translation invariant and homogeneous of degree one.
For convex bodies $K_0,K_1$ and $0<\theta<1$,
\begin{equation}\label{eq:renorm}
 \mathcal R(K_\theta)\ge(1-\theta)\mathcal R(K_0)+\theta\mathcal R(K_1).
\end{equation}
Equality holds if and only if $K_1=cK_0+b_0$ for some $c>0$ and $b_0\in\R^n$.
\end{theorem}

The local regularity result used to prove rigidity
(Proposition~\ref{prop:local}) also yields the following theorem for
strictly convex bodies. It requires no smoothness of $\partial K$.
The operator $\mathcal F_k$ is defined in Section~\ref{sec:branch}.

\begin{theorem}\label{th:strict}
Let $1\le k<n$ and let $K\subset\R^n$ be a strictly convex body, meaning
that $\partial K$ contains no nontrivial line segment. The solution $u_K$
of \eqref{eq:ext} with normalization \eqref{eq:infty} belongs to $C^\infty(\R^n\setminus K)$.
For every $t\in I_k$, the hypersurface $\{u_K=t\}=\partial K(t)$ is smooth
and all its principal curvatures are strictly positive. The linearization
of $\mathcal F_k(D^2u_K)=0$ is uniformly elliptic on every compact subset of
$\R^n\setminus K$.
\end{theorem}

For $k=1$ and $n\ge3$, Theorem~\ref{th:bm} recovers Borell's inequality
for Newtonian capacity~\cite{borell83} and the characterization of equality
for convex bodies due to Caffarelli, Jerison and Lieb~\cite{cjl}.
For $n=2$ and $k=1$, $\mathcal R$ coincides with logarithmic capacity
(see the \hyperlink{plane.capacity}{remark} after Lemma~\ref{lem:far}). Thus Theorem~\ref{th:renorm}
recovers Borell's planar inequality~\cite[Example 7.3, (7.2)]{borell}
and the equality characterization of Colesanti and Cuoghi~\cite{cc}.

For $1<p<n$, Colesanti and Salani~\cite{cs} proved the Brunn--Minkowski
inequality for variational $p$-capacity and characterized equality for
convex bodies. Akman~\cite{akman} extended the inequality to arbitrary
nonempty compact sets. Akman, Gong, Hineman, Lewis and
Vogel~\cite[Theorem A]{aghlv} proved the corresponding inequality for
nonlinear $\mathcal A$-capacity on compact convex sets of positive
$\mathcal A$-capacity, with rigidity under additional structural assumptions
on $\mathcal A$. For the corresponding results on $\mathcal A$-harmonic
logarithmic capacity, see~\cite{alsv}.

Crasta and Fragal\`a~\cite[Theorem 1]{cf} proved a Brunn--Minkowski
inequality for the principal eigenvalue of a class of fully nonlinear
homogeneous elliptic operators on bounded Lipschitz domains satisfying
a uniform exterior sphere condition.
For Hessian equations on bounded convex domains, Salani~\cite{salani}
obtained related inequalities in dimension three. In dimensions $n\ge4$,
Li, Ma and Salani~\cite[Theorem 1.2]{lms} and Li, Ma, Qiu and
Salani~\cite[Theorem 1.2]{lmqs} proved the inequality for the first
$2$-Hessian eigenvalue on smooth uniformly convex domains. The latter
authors also treated $2$-torsional rigidity~\cite[Theorem 1.4]{lmqs}.
For these $2$-Hessian functionals, equality for some $\theta\in(0,1)$
characterizes homothetic domains.

For $2\le k<n$, the rigidity statements in Theorems~\ref{th:bm}
and~\ref{th:renorm} hold for all convex bodies, including polytopes.
When $2k<n$, the inequality also covers lower-dimensional compact
convex sets. In this range,
Proposition~\ref{prop:flux} shows that the boundary flux of Ma and
Zhang~\cite[Remark 6.2]{ma} equals $k\HessCap_k(K)$ for smooth convex
bodies whose principal curvatures satisfy $\sigma_{k-1}(\kappa)>0$.

Cuoghi and Salani~\cite{csring} and Bianchini, Longinetti and
Salani~\cite{bls} used quasiconcave envelopes to study level sets in
convex rings. In the support coordinates of Longinetti and
Salani~\cite{ls}, we use the method of continuity to construct smooth
ring solutions whose level hypersurfaces have positive principal
curvatures (Proposition~\ref{prop:ring}). Comparison
with these solutions proves Theorem~\ref{th:level} for $k<n$. For $k=n$
the conclusion follows directly from convexity.

Following Colesanti and Salani~\cite{cs}, we interpolate sublevel sets
at equal levels in a common outer ball. The comparison of support functions
rests on the joint convexity of $Q_j(X,z)=z^\top D\log\sigma_j(X)z$
with $j=n-k$.
To pass from support functions to capacities, we compare each sublevel
set with the concentric ball of equal relative capacity. If the inner
body contains the origin in its interior and lies in $B_D$, a reflection
argument bounds the difference between the two support functions by
$2D$, uniformly in the level and the outer radius. This estimate gives
both inequalities. For $2k<n$ we first send the outer radius to
infinity and then let the level tend to $1$. For $n/2\le k<n$
we prove that $G(R)-A_R(K)$ has a finite limit and deduce concavity
from the asymptotics of the equal-capacity radii.

Smooth approximation need not preserve equality. We therefore apply
the level identities in Proposition~\ref{prop:ext} directly to the
original convex bodies. For $2k\ge n$
and $k<n$ we have $M(K(t))=M(K)+t$. When $2k>n$, a dilation changes the
level parameter, so we first normalize the radii and adjust the
interpolation weight. In both regimes, equality forces the two sets in
\eqref{eq:layer} to share a supporting hyperplane at every level after
the appropriate normalization.

The passage from homothetic level sets near infinity to the initial
bodies also arises in the equality problem for $p$-capacity. For convex
bodies and $1<p<n$, the $p$-capacitary potentials have nonvanishing
gradients and are real analytic. An identity between suitably rescaled
potentials near infinity therefore extends by analytic
continuation~\cite{akman,cs}. For nonlinear $\mathcal A$-capacity,
Akman et al.~\cite[Section 6]{aghlv} use unique continuation for a linear
elliptic equation with locally Lipschitz coefficients. For $2\le k<n$,
local $C^{1,1}$ bounds and $|Du|>0$ alone do not exclude degeneracy
of the linearization $D\sigma_k(D^2u)$.

In support coordinates, a single point of contact near infinity
suffices to prove homothety (Proposition~\ref{prop:contact}).
On the component of the common regularity region containing all
sufficiently high levels, the strong minimum principle gives
$h_{K_\theta(t)}=\av{h_{K_i(t)}}$. Equality in each convex summand of
\eqref{eq:sum} determines a constant dilation factor $c$ and yields
$\partial_t(h_{K_1(t)}-c h_{K_0(t)})=0$ there. A spherical eigenvalue
equation at one high level determines the translation even for $k=n-1$,
when the argument gives only a relation between traces of the matrices of principal radii.

To reach level zero, we use Proposition~\ref{prop:local}. In each
direction with a unique initial support point, it gives smoothness
and positive curvature at every positive level. Uniqueness separates
the relevant gradients from the gradient image of the inner boundary,
permitting a one-sided cutoff in the inverse Hessian estimate for the
equation of complementary order $n-k$. For a strictly convex body,
this proves Theorem~\ref{th:strict}. For general convex bodies, the
directions $\nu$ in which both initial bodies have a unique support
point form a dense set independent of $t$. For each such $\nu$, the
set $\{\nu\}\times I_k$ lies in the common regularity region and meets
the high levels. By connectedness it lies in the same component as
those levels. Thus the same dilation and translation apply at every
positive level along these normals. Continuity in $\nu$ and passage
to $t=0$ give the homothety of the initial bodies
(Section~\ref{sec:back}).

For Theorem~\ref{th:bm}, we prove the inequality in
Section~\ref{sec:absolutebm} and characterize equality in
Section~\ref{sec:absoluteeq}. For Theorem~\ref{th:renorm}, the
corresponding proofs appear in Sections~\ref{sec:radiusbm}
and~\ref{sec:renormeq}.

\section{Preliminaries and matrix inequalities}\label{sec:pre}
\subsection{Comparison and capacity}\label{sec:branch}

In dimension $m$ we set $\sigma_0=1$ and $\sigma_l=0$ for $l<0$ or
$l>m$. For $1\le l\le m$ write
\[
 \Gamma_l=\{M\in\Sym:\sigma_i(M)>0,\ 1\le i\le l\},
 \qquad T_{l-1}(M)=D\sigma_l(M).
\]
We identify derivatives using the trace inner product $A:B=\tr(AB)$. By G{\aa}rding's
theory~\cite{hl}, $\Gamma_l$ is the connected component of $\{\sigma_l>0\}$
containing the positive definite cone, and is convex. Adding a positive
semidefinite matrix preserves $\Gamma_l$, while adding a positive definite
matrix maps $\overline\Gamma_l$ into $\Gamma_l$.

The line $M+\R I$ meets $\Gamma_l$ in an open ray whose endpoint
determines $\mathcal F_l(M)$ uniquely by
$M-\mathcal F_l(M)I\in\partial\Gamma_l$. Thus
\[
 \mathcal F_l(M+cI)=\mathcal F_l(M)+c,\qquad
 \mathcal F_l(M)\ge c\iff M-cI\in\overline\Gamma_l .
\]
The second relation shows that $\mathcal F_l$ is concave, positively
homogeneous of degree one and monotone in the matrix order on all
symmetric matrices. If $\|M-N\|_{\rm op}\le h$, then $N-hI\le M\le N+hI$,
so $|\mathcal F_l(M)-\mathcal F_l(N)|\le h$.

We interpret \eqref{eq:ext} as $\mathcal F_k(D^2u)=0$. At a contact from above the test function
satisfies $D^2\phi\in\overline\Gamma_k$, and at a contact from below it satisfies
$D^2\phi\notin\Gamma_k$. At a point $x$ of twice differentiability, we test with the second-order
Taylor polynomial perturbed by $\pm\varepsilon|\cdot-x|^2$. Letting
$\varepsilon\downarrow0$, we obtain $D^2u(x)\in\partial\Gamma_k$.

For comparison, consider $\mathcal F_l(D^2u)=0$ in a bounded domain
$D\subset B_R$. Add $\eta(|x|^2-R^2)$ to the subsolution, with $\eta>0$.
Every upper test $\phi$ of the perturbed function satisfies
$\mathcal F_l(D^2\phi)\ge2\eta$. Suppose that the boundary values are
ordered but the perturbed subsolution exceeds the supersolution at an
interior point. Doubling the variables with penalty $|x-y|^2/(2\delta)$,
we obtain matrices $X\le Y$ in the closed second-order semijets by
\cite[Theorem 3.2]{cil}. This contradicts
$\mathcal F_l(X)\ge2\eta>0\ge\mathcal F_l(Y)$. Letting $\eta\downarrow0$
proves comparison. Truncating the exterior domain by large balls then
proves uniqueness. In the two cases of unbounded growth in \eqref{eq:infty}
we first multiply the subsolution by $\tau\in(0,1)$, let the outer radius
tend to infinity and only then let $\tau\uparrow1$.

Under the respective hypotheses of Ma and Zhang~\cite[Theorems 1.1, 1.3 and 1.2]{ma}, their solutions
for $2k<n$, $2k=n$ and $2k>n$ have the normalization \eqref{eq:infty} after adding $1$, leaving the
solution unchanged and subtracting $1$, respectively. Their smooth admissible approximations converge
locally uniformly and the right-hand sides tend locally uniformly to zero.
By making the contact strict, taking extrema on the approximations and
using the closedness of $\overline\Gamma_k$, we obtain the upper test
condition. If the Hessian of a lower test belonged to $\Gamma_k$, strict
positivity of $\sigma_k$ there would contradict the vanishing of the
right-hand sides.

For an open set $U$, let $\Phi^k(U)$ be the class of $k$-convex functions. A function
$\phi:U\to[-\infty,\infty)$ in this class is upper semicontinuous, is not identically $-\infty$ on
any component of $U$, and has the property that the Hessian of every upper test at a point where the
function is finite lies in $\overline\Gamma_k$. We use this upper semicontinuous representative. For
smooth functions the Hessian measure is $\mu_k[\phi]=\sigma_k(D^2\phi)\dd x$.
By Trudinger and Wang~\cite[Theorem 1.1]{tw2}, if $\phi_m,\phi\in\Phi^k(U)$
and $\phi_m\to\phi$ locally in measure, then $\mu_k[\phi_m]$ converges
weakly to $\mu_k[\phi]$ against every test function in $C_c(U)$.
In particular, this holds for convergence in $L^1_{\rm loc}(U)$.

For a bounded open set $U$ and a compact set $E\Subset U$, we use
the relative capacity of Trudinger and Wang~\cite[(3.1)]{tw}.
We define the absolute capacity by exhaustion. Thus
\begin{equation}\label{eq:capacity}
 \begin{aligned}
 C(E,U)&=\sup_{\phi\in\Phi^k(U),\, -1\le\phi\le0}\mu_k[\phi](E),\\
 C_R(E)&=C(E,B_R),\qquad \HessCap_k(E)=\lim_{R\to\infty} C_R(E).
 \end{aligned}
\end{equation}

Strict bounds $-1<\phi<0$ give the same supremum. For $0<\varepsilon<1/2$,
$(1-2\varepsilon)\phi-\varepsilon$ satisfies these bounds and has Hessian measure
$(1-2\varepsilon)^k\mu_k[\phi]$ by smooth approximation and weak continuity.
Letting $\varepsilon\downarrow0$ proves the claim.

Relative capacity is nondecreasing in the inner set and nonincreasing in the outer domain. Thus
$\HessCap_k(E)=\inf_{R:E\Subset B_R} C_R(E)$. Sandwiching a translated outer ball between concentric
balls shows that the limit is translation invariant. For $c>0$ put
$\phi_c(x)=\phi(x/c)$. For smooth $\phi$, a change of variables yields
\[
 \int \psi\,\dd\mu_k[\phi_c]
 =c^{n-2k}\int\psi(cx)\,\dd\mu_k[\phi](x),
 \qquad \psi\in C_c(cU).
\]
Throughout, we use the radial mollifiers $\zeta_a(x)=a^{-n}\zeta(x/a)$,
where $\zeta$ is smooth, positive in $B_1$, zero outside $B_1$ and
of integral one. On every relatively compact subdomain the mollifications
of a $k$-convex function are $k$-convex for small $a$ and decrease to the
function as $a\downarrow0$~\cite[Lemma 2.3]{tw2}. Local mollification
and weak continuity thus extend the measure identity to all
$\phi\in\Phi^k(U)$. Dilation defines a bijection between the admissible test
classes, so $C_{cR}(cE)=c^{n-2k}C_R(E)$ and $\HessCap_k(cE)=c^{n-2k}\HessCap_k(E)$.

We use the notation
\[
 d=n-1,\quad j=n-k,\quad q=n-2k,\quad
 \alpha=q/k\ \ (2k<n),\quad \beta=2-n/k .
\]
For $1\le k<n$ and $s>0$ define the radial profile and its normalization by
\[
 G(s)=
 \begin{cases}
 -s^\beta,&\beta<0,\\
 \log s,&\beta=0,\\
 s^\beta,&\beta>0,
 \end{cases}
 \qquad
 d_\beta=\begin{cases}|\beta|,&\beta\ne0,\\1,&\beta=0,\end{cases}
 \qquad c_{n,k}=\omega_n\binom nk d_\beta^k ,
\]
where $\omega_n=|B_1|$. In every case $G'(s)=d_\beta s^{\beta-1}>0$.
We use $A_R$ and $M_R$ from the introduction with these constants.
We write $D$ for Euclidean differentiation and $\nabla$ for covariant differentiation on the sphere.
We orient spheres by the outer normal and take their principal curvatures to be positive. Let $\Sym_m^+$ be
the cone of positive definite real symmetric matrices. Deletion of the entries with indices $i$ or
$i,a$ from an eigenvalue vector is denoted by $\lambda|i$ and $\lambda|ia$, respectively. For $y\ne0$
set
\[
 h_K(y)=\max_{x\in K}x\cdot y,\qquad
 F_K(\nu)=\{x\in K:x\cdot\nu=h_K(\nu)\},\quad \nu=y/|y|.
\]
The support function is positively homogeneous of degree one, with
$h_K(0)=0$. For sublevel sets write $h(\nu,t)=h_{K(t)}(\nu)$ and let
$h_t$ denote its derivative in $t$. We use $R$ for the radius of the
outer ball and $X_h$ for the matrix of principal radii of curvature.

\subsection{Spectral identities and rank-one perturbations}
\begin{lemma}\label{lem:spec}

Fix an integer $l$ with $1\le l\le d$. Let $M$ be a real symmetric matrix
with $d$ positive eigenvalues $\lambda_1,\dots,\lambda_d$ and one negative
eigenvalue $-\mu$. If $\sigma_l(M)=0$, then
\begin{equation}
 \mu=\frac{\sigma_l(\lambda)}{\sigma_{l-1}(\lambda)},\quad
 M\in\partial\Gamma_l,\quad T_{l-1}:=D\sigma_l(M)>0,\quad
 D\mathcal F_l=\frac{T_{l-1}}{\tr T_{l-1}} . \label{eq:spectrum}
\end{equation}
It suffices to assume $\sigma_l(M)=0$ and positivity of the restriction
of $M$ to a hyperplane. In that case $M$ has the stated signature.
\end{lemma}
\begin{proof}
The first identity follows from $\sigma_l(M)=\sigma_l(\lambda)-\mu\sigma_{l-1}(\lambda)=0$. Newton's
inequalities imply that the successive ratios $\sigma_i(\lambda)/\sigma_{i-1}(\lambda)$ for the
positive eigenvalues are strictly decreasing. Hence
$\sigma_i(M)>0$ for $1\le i<l$, so $M\in\partial\Gamma_l$.
The derivative in the negative eigendirection is $\sigma_{l-1}(\lambda)>0$.
For the $i$th positive eigendirection it is
\[
 \sigma_{l-1}(\lambda|i)-\mu\sigma_{l-2}(\lambda|i)=
 \frac{\sigma_{l-1}(\lambda|i)^2-
       \sigma_{l-2}(\lambda|i)\sigma_l(\lambda|i)}
      {\sigma_{l-1}(\lambda)}>0 .
\]
These derivatives are the eigenvalues of the Newton tensor in a diagonal
frame. Differentiating $\sigma_l(M-\mathcal F_l(M)I)=0$ is legitimate by
the implicit function theorem, since the derivative with respect to the
scalar shift is $-\tr T_{l-1}<0$. This proves the derivative identity in
\eqref{eq:spectrum} and local smoothness of $\mathcal F_l$.
If we only know that a tangential block of dimension $d$ is positive definite and $\sigma_l=0$,
interlacing implies at least $d$ positive eigenvalues. The equation forces the remaining eigenvalue to
be strictly negative. See also~\cite{twx} for the spectral classification of homogeneous Hessian
equations.
\end{proof}
\begin{lemma}\label{lem:conv}
For $X\in\Sym_m^+$ and $0\le j\le m$, let $L_j(X)=D\log\sigma_j(X)$,
with $L_0=0$. The function $Q_j(X,z)=z^\top L_j(X)z$ is jointly convex
on $\Sym_m^+\times\R^m$.
\end{lemma}
\begin{proof}
For $j=0$ we have $Q_0=0$. For $j\ge1$ each principal minor is affine along a rank-one perturbation.
Thus for $a>0$,
\[
 \sigma_j(X-zz^\top/a)=\sigma_j(X)\big(1-Q_j(X,z)/a\big).
\]
If the right-hand side is positive, then $\sigma_j>0$ along the entire segment from $X$ to
$X-zz^\top/a$. Its endpoint therefore belongs to $\Gamma_j$. Consequently,
\[
 a>Q_j(X,z)\quad\Longleftrightarrow\quad X-zz^\top/a\in\Gamma_j .
\]
For fixed $v$, the function $(z,a)\mapsto(v\cdot z)^2/a$ is convex
for $a>0$. Hence $zz^\top/a$ is convex in the matrix order. Since $\Gamma_j$
is convex and is preserved under addition of positive semidefinite matrices,
the condition on the right defines a convex set. This is the strict epigraph
of $Q_j$, which proves joint convexity.
\end{proof}
For $1\le j\le m$, differentiating $\log\sigma_j(X+tI)$ at $t=0$ yields
\[
 \tr L_j(X)=(m-j+1)\frac{\sigma_{j-1}(X)}{\sigma_j(X)} .
\]
Indeed, in an eigenbasis each product of $j-1$ distinct eigenvalues occurs
$m-j+1$ times in the derivative of $\sigma_j(X+tI)$. When $m=d=n-1$ and
$j=n-k$, the coefficient is $k$.
\begin{lemma}\label{lem:inj}
If $2\le j\le m$, then $L_j$ is injective on $\Sym_m^+$.
\end{lemma}
\begin{proof}
By G{\aa}rding's theory
$\sigma_j^{1/j}$ is concave, and so is $\log\sigma_j$. If $L_j(X)=L_j(X+H)$, the function
$\log\sigma_j(X+tH)$ has equal derivatives at the two endpoints of $[0,1]$ and is therefore affine on
this interval. The polynomial $\sigma_j(X+tH)$ then agrees there with the exponential of an affine
function. Differentiating $j+1$ times shows that the exponent has zero slope. Thus the polynomial is
a positive constant on the entire line. The line passes through the positive definite matrix $X$, so
connectedness places it in $\Gamma_j\subseteq\Gamma_2$. Consequently, for every real $t$ we have
$\tr(X+tH)>0$, forcing $\tr H=0$. If $H\ne0$, the quadratic coefficient of $\sigma_2(X+tH)$ is
$-\tr(H^2)/2<0$, contradicting positivity on the entire line.
\end{proof}

\begin{lemma}\label{lem:extension}
Let $\mathcal A$ be a nonempty compact set on which $\mathcal F_k$ is
smooth and $\lambda I\le D\mathcal F_k\le\Lambda I$ for some $0<\lambda\le\Lambda$.
The operator
\begin{equation}\label{eq:extop}
 \widehat F(N)=\inf_{M\in\mathcal A}D\mathcal F_k(M):N
\end{equation}
is concave, agrees with $\mathcal F_k$ on $\mathcal A$, and satisfies
\[
 \lambda\tr H\le\widehat F(N+H)-\widehat F(N)\le\Lambda\tr H\qquad(H\ge0).
\]
\end{lemma}
\begin{proof}
Each linear functional in the infimum satisfies these increment bounds,
which pass to the infimum. The infimum of linear functionals is concave.
Concavity and homogeneity of $\mathcal F_k$ imply
$\mathcal F_k(N)\le D\mathcal F_k(M):N$ with equality at $N=M$.
\end{proof}

\subsection{Continuity of capacity from above}
\begin{lemma}\label{lem:decreasing}
Let $E_1\supseteq E_2\supseteq\cdots$ be compact sets with intersection
$E$ and $E_1\Subset B_R$. Then
$C_R(E_m)\downarrow C_R(E)$ and $\HessCap_k(E_m)\downarrow\HessCap_k(E)$.
\end{lemma}
\begin{proof}
Fix $R$ and consider any sequence of test functions $\phi_m$ in
\eqref{eq:capacity} on $B_R$. They are subharmonic with values in $[-1,0]$.
By local $L^1$ compactness a subsequence converges in $L^1_{\rm loc}$
to a function whose subharmonic representative $\phi$ takes values in
$[-1,0]$. Fix an open set $V\Subset B_R$ and $0<a<\dist(V,\partial B_R)$.
By Trudinger and Wang~\cite[Lemma 2.3]{tw2}, $\phi_m*\zeta_a$ is
$k$-convex on $V$. For fixed $a$ these convolutions converge in
$C^2_{\rm loc}(V)$ to $\phi*\zeta_a$, whose Hessian therefore lies in
$\overline\Gamma_k$. Since $\phi$ is subharmonic, $\phi*\zeta_a$
decreases to $\phi$ as $a\downarrow0$. Hence $\phi\in\Phi^k(B_R)$
by the decreasing approximation criterion~\cite[Lemma 2.4]{tw2}.
By Trudinger and Wang~\cite[Theorem 1.1]{tw2},
$\mu_k[\phi_m]\rightharpoonup\mu_k[\phi]$ along this subsequence. Testing against a nonnegative continuous cutoff
with compact support in $B_R$ equal to one on $E_1$ bounds their masses
on $E_1$. Applying this to a hypothetical sequence of diverging masses
shows that $C_R(E_1)<\infty$.

Now choose $\phi_m$ such that $C_R(E_m)\le\mu_k[\phi_m](E_m)+1/m$
and extract a subsequence as above. For fixed $N$, $E_m\subset E_N$
for $m\ge N$. The upper bound for weak convergence on the compact set
$E_N$ and monotonicity of $C_R(E_m)$ imply
\[
 \limsup_{m\to\infty} C_R(E_m)\le\mu_k[\phi](E_N)
 \xrightarrow[N\to\infty]{}\mu_k[\phi](E)\le C_R(E).
\]
The opposite inequality follows by monotonicity. Every ball $B_R$ containing $E$ in its interior contains $E_m$ for
all sufficiently large $m$.
Hence $\limsup_m\HessCap_k(E_m)\le C_R(E)$ for each such $R$. Taking the
infimum in $R$ and using monotonicity proves the second assertion.
\end{proof}

\section{Support functions and convex rings}\label{sec:ring}

\subsection{The equation in support coordinates}\label{sec:support}
Let $1\le k<n$. Consider a smooth solution $v$ of the homogeneous equation
in a convex ring whose inner body contains the origin in its interior.
Suppose that $v$ extends continuously to the two boundary components
with constant values $a$ on the inner boundary and $b>a$ on the outer
boundary. Assume that $x\cdot Dv>0$ in the ring and that the level
hypersurfaces have positive principal curvatures. We use the support
coordinates of Longinetti and Salani~\cite[Theorem 5.7, (40) and
Corollary 6.2]{ls}.

Fix $t\in(a,b)$. The intersection of the ring with each ray $r\xi$
from the origin is an interval. Since $\partial_r v(r\xi)>0$ there
and the endpoint values are $a$ and $b$, the ray meets $\{v=t\}$
exactly once. The implicit function theorem gives a smooth radial graph.
Its Gauss map, expressed in the radial parameter $\xi$, is a local
diffeomorphism by positive curvature. Since $\nu(\xi)\cdot\xi>0$,
the normalized straight-line homotopy joins this map to the identity.
It is therefore a covering of degree one. For each unit vector $\nu$,
any maximizer of $x\cdot\nu$ on the enclosed body has outer normal
$\nu$ and is thus unique. Every tangent plane to the graph is therefore
a supporting plane. Since $\nu(\xi)\cdot\xi>0$, the plane at the point
on the ray through $\xi$ separates the body from all points farther
out on that ray. The enclosed body is thus the intersection of its
supporting half-spaces and is convex. Writing $h=h(\nu,t)$ for its
support function, put
\[
 X=\nabla^2 h+hI>0,\qquad s=h_t=1/|Dv|,\qquad z=\nabla s,\qquad
 x=h\nu+\nabla h .
\]
In an orthonormal tangent frame, $x_a=X e_a$ and $x_t=s\nu+z$. Differentiating $Dv(x)=\nu/s$ and
placing the normal component last, we obtain
\begin{equation}
 D^2v=\begin{pmatrix}
 s^{-1}X^{-1}&-s^{-2}X^{-1}z\\
 -s^{-2}z^\top X^{-1}&s^{-3}(z^\top X^{-1}z-h_{tt})
 \end{pmatrix}. \label{eq:hess}
\end{equation}
Denote the tangential block, mixed column and normal entry in \eqref{eq:hess} by $A,\ell,m$,
respectively. Grouping the principal minors according to whether they contain the last index yields
\[
 0=\sigma_k(A)+m\sigma_{k-1}(A)-\ell^\top T_{k-2}(A)\ell,
 \qquad T_{-1}=0 .
\]
Divide by $s^{-3}\sigma_{k-1}(A)>0$. For the constant term use
$\sigma_l(X^{-1})=\sigma_{d-l}(X)/\det X$. For the quadratic term in $z$,
logarithmic differentiation of the same identity with $l=k-1$ yields
\[
 X^{-1}-X^{-1}L_{k-1}(X^{-1})X^{-1}=L_j(X).
\]
The equation becomes
\begin{equation}\label{eq:support}
 h_{tt}=B(X,z,s)=z^\top L_j(X)z+s^2\,\frac{\sigma_{j-1}(X)}{\sigma_j(X)}>0 .
\end{equation}
In particular, along any fixed normal direction, $|Dv|=1/h_t$ decreases strictly as the level increases.

\begin{lemma}\label{lem:structure}
On the domain $X>0$, $z\in\R^d$, $s>0$, the function $B$ is jointly convex and positively homogeneous
of degree one. If $M=L_j(X)$, $A=-B_X$ and $q_0=Mz$, then $A-q_0q_0^\top>0$.
\end{lemma}
\begin{proof}
Applying the trace identity following Lemma~\ref{lem:conv} with
$d-j+1=k$, we obtain
\begin{equation}\label{eq:sum}
 B(X,z,s)=Q_j(X,z)+k^{-1}\sum_{i=1}^d Q_j(X,se_i).
\end{equation}
Joint convexity follows from Lemma~\ref{lem:conv} applied to each
summand. The identity $L_j(cX)=c^{-1}L_j(X)$ implies homogeneity.
Fix $j$ and write $Q=Q_j$.
In an eigenframe of $X$, for any vector $w$,
\[
\begin{aligned}
 &-Q_X:ww^\top-(w^\top Mz)^2\\
 &\qquad=\sum_{i<l}\left(M_{ii}M_{ll}-\frac{\sigma_{j-2}(X|il)}{\sigma_j(X)}\right)
           (w_i z_l-w_l z_i)^2\ge0 .
\end{aligned}
\]
To check the sign, denote by $E_r$ the $r$th elementary symmetric function
after deleting the $i$th and $l$th eigenvalues of $X$. Multiplying the
coefficient of $(w_i z_l-w_l z_i)^2$ by $\sigma_j(X)^2$ yields
$E_{j-1}^2-E_{j-2}E_j\ge0$ by Newton's inequalities.
Replacing $z$ by $se_i$ and summing over the frame, we find $w^\top(A-q_0q_0^\top)w\ge s^2|Mw|^2/k$,
which is strictly positive for $w\ne0$.
\end{proof}

Write $X_h=\nabla^2h+hI$ and $J(h)=(X_h,\nabla h_t,h_t)$. The linearization of $h_{tt}-B(J(h))=0$ is
\begin{equation}\label{eq:lin}
 \LA_h f=f_{tt}+A:(\nabla^2f+fI)-2q_0\cdot\nabla f_t-B_s f_t .
\end{equation}
Its principal part is strictly elliptic by the Schur complement criterion. By Euler's identity,
$\LA_h h=0$. When $h>0$, the conjugated operator $h^{-1}\LA_h(h\,\cdot)$ has no zeroth-order term.

\subsection{Solvability and positive curvature in a fixed ring}
Ma and Zhang~\cite[Theorem 3.1]{ma} proved $C^{1,1}$ solvability of the homogeneous ring problem when
the inner domain is convex and both boundary components are smooth and strictly $(k-1)$-convex. We
assume that both boundary components have positive principal
curvatures and prove smoothness up to the boundary and positive
curvature of every level hypersurface.

\begin{proposition}\label{prop:ring}
Let $1\le k<n$ and let $P,L\subset\R^n$ be convex bodies with $0\in\operatorname{int}P$ and
$P\Subset\operatorname{int}L$. Assume that $\partial P,\partial L$ are $C^\infty$ hypersurfaces with
all principal curvatures strictly positive. In $U=\operatorname{int}L\setminus P$ the problem
\[
 \mathcal F_k(D^2v)=0,\qquad v|_{\partial P}=0,\qquad v|_{\partial L}=1
\]
has a unique admissible solution. It is smooth up to the boundary, satisfies $x\cdot Dv>0$, and all
its level hypersurfaces have strictly positive principal curvatures.
\end{proposition}
\begin{proof}
We start the method of continuity on a concentric annulus. The estimates
along the path may depend on the least principal curvature of each
boundary component. With $G$ as in Section~\ref{sec:branch}, the function
\[
 v(x)=\frac{G(|x|)-G(r)}{G(R)-G(r)}
 \qquad (x\in B_R\setminus\overline B_r)
\]
has the prescribed boundary values. Writing $\rho$ for the radial variable, we have
\[
 \sigma_k(D^2v)=\binom{d}{k-1}
 \left(\frac{v'}{\rho}\right)^{k-1}
 \left(v''+\frac{n-k}{k\rho}v'\right).
\]
Thus $v'>0$, and Lemma~\ref{lem:spec} places the solution on the admissible branch.

To construct the path, interpolate linearly from the support functions of two concentric balls of
radii $r_1<r_2$ to $h_P,h_L$, respectively, with parameter $\tau\in[0,1]$. The matrices of principal
radii on the two boundaries are convex combinations of positive definite matrices. The difference
between the outer and inner support functions is bounded below by
$(1-\tau)(r_2-r_1)+\tau\min_{\Sph}(h_L-h_P)>0$. Linear interpolation between the two radial graphs
defines a smooth family of identifications with a fixed annulus.

To prove openness, impose $x\cdot Dv>0$ and positivity of all principal
curvatures of the level hypersurfaces along the solution branch. Both
conditions are open. The tangential block $D^2v|_{(Dv)^\perp}$ is positive
definite, so Lemma~\ref{lem:spec} ensures uniform ellipticity on the closed
ring at each solution already obtained. After pullback the linearization
has no zeroth-order term. By the maximum principle and Schauder theory it
maps the zero boundary subspace of $C^{2,\gamma}$ isomorphically onto
$C^\gamma$. Subtracting an extension of the boundary data, we apply the
implicit function theorem. Schauder estimates then imply smoothness of
nearby solutions.

For closedness, we first bound the gradient in the original rings.
Below $P,L$ denote the bodies at parameter $\tau$, and the constants
are independent of $\tau$. By comparison, $0\le v\le1$. At $p\in\partial P$
choose $c>0$ small
enough that $c(x-p)\cdot\nu_P(p)$ is a lower barrier. For an upper barrier
take an interior tangent ball of uniform radius and use the radial potential in
a concentric annulus of width smaller than the uniform separation of the two
boundary components. The potential is zero on the inner sphere and one on the
outer sphere of this annulus. In the intersection with $U$ its boundary values
dominate those of $v$. Comparing the normal derivatives at $p$ now yields
$0<c\le v_\nu\le C$ on $\partial P$.

Fix a common inner ball $\overline B_r(0)\subset\operatorname{int}P$. Let $H$ be harmonic in
$\operatorname{int}L\setminus\overline B_r$ with value zero on the inner sphere and $1$ on the outer
boundary. Since $\Delta v\ge0$ and $H\ge0$, we have $v\le H$. Hence on $\partial L$ we have
$v_\nu\ge H_\nu>0$. The Hopf lemma, compactness of the path and continuous dependence in $C^1$ of the
harmonic solutions after pullback ensure a uniform positive lower bound. Let $\gamma_L$ be the gauge of
$L$. Choose $\eta>0$ so that on the inner boundary $\gamma_L\le1-\eta$. For $A\ge1/[1-(1-\eta)^2]$
the convex function $1+A(\gamma_L^2-1)$ is nonpositive on the inner boundary and equals $1$ on the
outer boundary, giving an upper bound for $v_\nu$.

Write $\LA_v=\mathcal F_k^{ab}(D^2v)\partial_{ab}$. Invariance under translations and dilations implies
$\LA_v v_i=0$ and $\LA_v(x\cdot Dv)=0$. The maximum principle and the positive lower bounds for the
support functions on both boundaries yield $x\cdot Dv\ge c$ and $|Dv|\le C$. Here we used
$D\mathcal F_k(D^2v):D^2v=0$.

We next bound the second derivatives, beginning at the boundary. On each
component use the outward normal of the corresponding convex body. Since the boundary data are
constant, the tangential block satisfies $A=(v_{ab})=v_\nu\,\mathrm{II}$. Thus $|A|\le C$ and
$\sigma_{k-1}(A)\ge c$, including the case $k=1$. For the mixed derivatives, fix a boundary point $p$
and a unit tangent vector $e$. Choose an infinitesimal rigid motion $Y=e+S(x-p)$ with $S^\top=-S$
such that
\[
 (Y\cdot\nu)(p)=0,\qquad D_\tau(Y\cdot\nu)(p)=0
 \quad(\tau\perp\nu).
\]
One can prescribe $S\nu=(D\nu)e$ and extend by skew-symmetry. Then $|Yv|\le C|x-p|^2$ on that
boundary component, and invariance under rotations and translations implies $\LA_v(Yv)=0$.

Let $r$ denote the signed distance to the boundary of the corresponding body, positive outside and
negative inside. In a sufficiently narrow collar of fixed width, the Hessian of
$\Phi=r+r^2$ has normal eigenvalue $2$ and tangential eigenvalues
$(1+2r)\kappa_i/(1+r\kappa_i)$. Its spectrum stays in a compact subset of $\Gamma_k$. Concavity,
homogeneity and $\tr D\mathcal F_k=1$ imply
\[
 \LA_v\Phi\ge\mathcal F_k(D^2\Phi)\ge c_0>0.
\]
Choose $a$ so that $W=v-v(p)-a\Phi\ge c|r|$ in the collar. At the inner boundary take $a>0$ small,
using the linear lower bound along normals supplied by the affine barriers. At the outer boundary
take $a$ large, using the gradient bound. In both cases $\LA_v W\le-ac_0$. First choose $B$ large and
then $A_0$ large, and apply the minimum principle to $A_0W+B|x-p|^2\pm Yv$. On the actual boundary,
$B|x-p|^2$ dominates $|Yv|$. On the opposite edge of the collar, $W$ has a positive lower bound.
Since $\LA_v|x-p|^2=2$, the choice $A_0ac_0\ge2B$ makes the linearized operator nonpositive on both
test functions. Differentiate at $p$ in the normal direction pointing into the ring. Skew-symmetry of
$S$ implies $(S\nu)\cdot Dv=0$, giving $|v_{e\nu}|\le C$.

Write $\ell=(v_{a\nu})$. Solving the block identity in Section~\ref{sec:support} for the second
normal derivative yields
\[
 v_{\nu\nu}=\frac{\ell^\top T_{k-2}(A)\ell-\sigma_k(A)}
                    {\sigma_{k-1}(A)} .
\]
The denominator is bounded away from zero and the tangential and mixed estimates bound the numerator.
This controls the Hessian on both boundaries. In the interior, differentiating the concave equation
twice in a fixed direction shows that $\LA_v v_{ee}\ge0$, so the boundary bounds each second directional
derivative from above. The lower bound follows from $\Delta v\ge0$.

To obtain uniform ellipticity along the path we must also control the radii of curvature of the level
hypersurfaces. Let $Y$ generate a rotation of the sphere and write $h_\tau$ for the rotated support
function. Since rotations preserve \eqref{eq:support}, two differentiations in a fixed frame yield
\[
 \LA_h(Y^2h)=D^2B(J(h))[\dot J,\dot J]\ge0,\qquad
 \dot J=J(Yh).
\]
For each solution already on the branch, Lemma~\ref{lem:structure} ensures
strict ellipticity on the compact cylinder, and $h$ is bounded away from
zero. Applying the maximum principle to $Y^2h/h$ with the conjugated
operator following \eqref{eq:lin} gives
\begin{equation}\label{eq:rotation}
 \sup_{\Sph\times[0,1]}\frac{Y^2h}{h}
 \le\max_{t=0,1}\sup_{\nu\in\Sph}\frac{Y^2h}{h}.
\end{equation}
The right-hand side depends only on the two boundary support functions.
For a given $\nu$ and unit tangent vector $e$, rotate at unit angular
speed in the plane they span. The orbit of $\nu$ is a great circle, so
$Y^2h(\nu)=\nabla^2h[e,e]$. The two boundary support functions bound $h$
above and away from zero. The boundary radii are uniformly bounded, and
\eqref{eq:rotation} now implies $X_h\le CI$. By \eqref{eq:hess} and the
gradient lower bound, the tangential block has a uniform positive lower bound. Interlacing and the
second derivative estimates imply $c\le\lambda_i\le C$. By \eqref{eq:spectrum} the absolute value of
the negative eigenvalue is also bounded away from zero. The linearization is therefore uniformly
elliptic along the path.

Let $\mathcal A$ be the closure of all Hessians attained along the
solution branch. By the preceding bounds and Lemma~\ref{lem:spec},
$\mathcal A$ satisfies the hypotheses of Lemma~\ref{lem:extension}. Hence the same concave,
uniformly elliptic operator $\widehat F$ satisfies $\widehat F(D^2v)=0$
for every solution on the branch.

For $-v$ use the convex operator $N\mapsto-\widehat F(-N)$. We apply Silvestre and
Sirakov~\cite[Theorem 1.4(b) and the subsequent comment]{ss}. The operator is independent of
position, function value and gradient, and satisfies the uniform ellipticity and spatial continuity
hypotheses. The required global a priori estimate for the frozen equation follows from convexity. The
domains along the path have uniformly smooth boundary charts and a positive uniform separation
between the two components. The constant boundary data admit uniformly smooth extensions. We obtain a
uniform global $C^{2,\gamma}$ bound for some $\gamma\in(0,1)$. Pulling back to the fixed annulus and
passing to a subsequence in a lower H\"older exponent produces a limit with positive radial derivative
and positive principal curvatures. Schauder bootstrapping on the smooth branch of the original
equation yields smoothness. This proves closedness. Uniqueness follows by comparison.
\end{proof}

\subsection{Convexity of exterior sublevel sets}\label{sec:short}

\begin{proof}[Proof of Theorem~\ref{th:level}]
First suppose $1\le k<n$. Translate $K$ so that $0\in\operatorname{int}K$.
Since the growth exponent in the power-law case is less than $1$, translations preserve
\eqref{eq:infty}. Choose smooth uniformly convex bodies $P_m\supset K$ with $P_m\to K$. For example,
smooth $h_K$ by averaging over rotations and add a positive constant larger than the uniform
approximation error but tending to zero. This ensures both outer containment and positive definiteness
of the matrix of principal radii. By continuity, $\e_m=\max_{P_m}u\to0$.

Fix $m$ and choose $R$ with $P_m\subset B_R$. Let $v$ be the solution of Proposition~\ref{prop:ring}
in $B_R\setminus P_m$, extended by zero on $P_m$. The radial graph representation and positive
principal curvatures imply convexity of the sublevel sets of $v$. Put
\[
 m_R=\min_{\partial B_R}u>0,\qquad m_R^+=\max_{\partial B_R}u.
\]
Positive homogeneity shows that $m_Rv$ and $\e_m+m_R^+v$ both solve the equation in the ring. Their
inner boundary values are $0,\e_m$, respectively, and their outer values are $m_R,\e_m+m_R^+$.
Comparison in the ring and the values on $P_m$ imply
\[
 m_Rv\le u\le\e_m+m_R^+v\qquad\text{in }\overline B_R .
\]
For fixed $x,y\in B_R$ and $z=(1-\lambda)x+\lambda y$, quasiconvexity of $v$ yields
\[
 u(z)\le\e_m+m_R^+\max\{v(x),v(y)\}
 \le\e_m+\frac{m_R^+}{m_R}\max\{u(x),u(y)\}.
\]
In the three cases of \eqref{eq:infty}, both $m_R,m_R^+$ are asymptotic to $1$, $\log R$ or
$R^{2-n/k}$, respectively. Thus $m_R^+/m_R\to1$. Sending $R\to\infty$ and then $m\to\infty$ implies
\eqref{eq:qc}.

When $k=n$, $\overline\Gamma_n$ is the positive semidefinite cone. In the exterior, admissibility
implies that every upper test for $u$ has positive semidefinite Hessian. On $K$ an upper test has a
local minimum at the contact point because $u\ge0$ and $u|_K=0$. The same Hessian condition therefore
holds throughout space and implies convexity of $u$. Indeed, suppose that $u$ lies strictly above its
chord $\ell$ somewhere on a segment. Take arclength coordinate $s\in[0,l]$ and transverse coordinates
$w$. For sufficiently small $\gamma>0$ the maximum of $u(s,0)-\ell(s)-\gamma s(l-s)$ is positive. By
continuity, choose a thin closed cylinder about the segment so that the difference on both end disks
is less than this positive maximum. Then take $C$ so large that
\[
 u(s,w)-\ell(s)-\gamma s(l-s)-C|w|^2
\]
is also smaller on the lateral boundary. The maximum is attained in the interior of the cylinder.
Adding this maximum to $\ell(s)+\gamma s(l-s)+C|w|^2$ defines an upper test with second derivative
$-2\gamma$ along the segment, a contradiction. Finally, \eqref{eq:infty} makes each of the specified
sublevel sets bounded. They are closed and contain $K$, hence are convex bodies.
\end{proof}
\begin{remark}\label{rem:bls}
The same convex function $B$ verifies the condition of Bianchini,
Longinetti and Salani~\cite[Theorem 3.8, (3.10)]{bls}.
For $w=1-v$ use the continuous degenerate elliptic operator
$\mathcal H(H)=-\mathcal F_k(-H)$ on all symmetric matrices.
Take the last coordinate direction along $Dw$ and set \mbox{$J_0=(I_n\ \ 0)$}.
In tangential, normal and auxiliary coordinates their matrices have the form
\[
 \mathbb B=\begin{pmatrix}-X&0&z\\0&0&s\\ z^\top&s&-\tau\end{pmatrix},
 \qquad X>0,\quad s>0,\quad z\in\R^d,\quad\tau\in\R .
\]
Block inversion gives \eqref{eq:hess} with $h_{tt}$ replaced by $\tau$
for $-s^{-1}J_0\mathbb B^{-1}J_0^\top$. At $\tau=B(X,z,s)$ this
matrix belongs to $\partial\Gamma_k$. Decreasing $\tau$ increases the
normal entry, whose linearized coefficient is positive at the zero.
By monotonicity,
\[
 \mathcal H(s^{-1}J_0\mathbb B^{-1}J_0^\top)\ge0
 \quad\Longleftrightarrow\quad \tau\ge B(X,z,s).
\]
This epigraph is convex, as is its product with the outer convex domain.
Thus for a classical ring solution with $|Dv|>0$, continuous up to
the boundary with values $0,1$, their theorem makes the quasiconcave
envelope of $w$ a viscosity subsolution. Its positive superlevel sets
are convex hulls of compact subsets of the outer domain, so it takes
value zero on the outer boundary. On the inner boundary it equals one
by comparison with $w$ and the constant one. Comparison in the ring
shows that $w$ coincides with its envelope. Thus the sublevel sets of $v$
are convex.
\end{remark}

\section{The two Brunn--Minkowski inequalities}\label{sec:finite}
For $1\le k<n$, we compare sublevel sets in a common outer ball.
Two different limiting arguments then yield the two inequalities
from the same reflection estimate. We treat equality in
Section~\ref{sec:eq}.

\subsection{Minkowski interpolation of sublevel sets}
\begin{lemma}\label{lem:incl}
Let $P_0,P_1\Subset B_R$ be smooth uniformly convex bodies with the origin in their interiors, and
put $P_\theta=\av{P_i}$. Let $v_i$ be the solution of Proposition~\ref{prop:ring} in
$B_R\setminus P_i$, extended by zero on the inner body. Write $P_i(t)=\{v_i\le t\}$ for
$i=0,1,\theta$. Then
\begin{equation}
 {\ \av{P_i(t)}\ \subseteq\ P_\theta(t)\quad(0\le t\le1).\ } \label{eq:ringmix}
\end{equation}
\end{lemma}
\begin{proof}
Set $h_i=h_{P_i(t)}$ and $H=\av{h_i}$. By linearity of $J$, equation \eqref{eq:support} and
Lemma~\ref{lem:structure},
\[
 H_{tt}=\av{B(J(h_i))}\ \ge B(J(H)).
\]
Put $w=h_\theta-H$. By the tangent plane inequality for $B$ at $J(h_\theta)$,
\[
 w_{tt}\le B(J(h_\theta))-B(J(H))\le DB(J(h_\theta))\,J(w).
\]
Thus $\LA_{h_\theta}w\le0$ and $w=0$ on both ends. Using the conjugation after \eqref{eq:lin} and
applying the minimum principle to $w/h_\theta$ yields $w\ge0$.
\end{proof}
\subsection{Relative capacity and flux}\label{sec:relflux}
\begin{lemma}\label{lem:flux}
Let $1\le k<n$ and let $P,L$ be convex bodies with $0\in\operatorname{int}P$
and $P\Subset\Omega=\operatorname{int}L$. Assume that both boundaries are
$C^\infty$ with strictly positive principal curvatures. Extend the solution
$v$ of Proposition~\ref{prop:ring} by zero on $P$ and set $U=v-1$ in
$\Omega$. Then $U\in\Phi^k(\Omega)$,
$\mu_k[U]$ is supported on $\partial P$, and
\begin{equation}
 C(P,\Omega)=\mu_k[U](\Omega)
 =\frac1k\int_{\partial P}|Dv|^k\sigma_{k-1}(\kappa)\dd S . \label{eq:flux}
\end{equation}
Here $Dv$ is taken from the ring and $\kappa$ is the vector of principal
curvatures of $\partial P$ with respect to the outer normal of $P$.
\end{lemma}
\begin{proof}
For $0<\delta<1$, the function $\max\{U,-1+\delta\}$ is constant in a
neighborhood of $P$ and is $k$-convex off $P$ as the maximum of two
$k$-convex functions. Indeed, an upper test for a maximum is an upper
test for each active branch. Uniform convergence as $\delta\downarrow0$
implies $U\in\Phi^k(\Omega)$. By locality, $\mu_k[U]$ vanishes both in
$\operatorname{int}P$ and in $\Omega\setminus P$. Since $-1\le U\le0$,
we may test in \eqref{eq:capacity} to obtain
$C(P,\Omega)\ge\mu_k[U](P)=\mu_k[U](\Omega)$.

For the reverse bound, fix an admissible test $\phi$ in \eqref{eq:capacity}
and $0<\epsilon<1$. Put
\[
 \phi_\epsilon=(1-\epsilon)\phi-\epsilon/2,\qquad
 W=\max\{U,\phi_\epsilon\}\in\Phi^k(\Omega).
\]
Since $-1+\epsilon/2\le\phi_\epsilon\le-\epsilon/2$ and $U$ is continuous
with values $-1$ on $P$ and $0$ on $\partial L$, we have $W=\phi_\epsilon$
near $P$ and $W=U$ in an inner collar of $\partial L$ disjoint from $P$.
Both Hessian measures vanish in this collar.

Choose $D=(1-\delta)\Omega$ with $\delta>0$ so small that $P\Subset D$,
$\overline D\subset\Omega$ and $\Omega\setminus D$ lies in the collar.
This is possible since $0\in\operatorname{int}P$ and $L$ is convex.
On a fixed neighborhood of $\overline D$ compactly contained in
$\Omega$, put $U_a=U*\zeta_a$ and $W_a=W*\zeta_a$ with the same radial
kernel as in Section~\ref{sec:branch}. For sufficiently small $a$ both
are $k$-convex~\cite[Lemma 2.3]{tw2}. They coincide near $\partial D$
because the convolution there samples only the collar where $U=W$.
For a smooth function $f$ write
\[
 N(f)=T_{k-1}(D^2f)Df,\qquad
 \operatorname{div}N(f)=k\sigma_k(D^2f).
\]
Indeed, the columns of $T_{k-1}(D^2f)$ are divergence free. In each
minor the third derivatives cancel in pairs by antisymmetry and commutation
of mixed derivatives. The remaining term is
$T_{k-1}(D^2f):D^2f=k\sigma_k(D^2f)$ by homogeneity.
The divergence theorem gives
\[
 k\mu_k[W_a](D)=\int_{\partial D}N(W_a)\cdot\nu_D\dd S
 =\int_{\partial D}N(U_a)\cdot\nu_D\dd S=k\mu_k[U_a](D),
\]
where $\nu_D$ is the outer unit normal. The mollifications converge
locally in $L^1$, and $\partial D$ has zero mass for both limiting
measures. Weak continuity~\cite[Theorem 1.1]{tw2} therefore implies
$\mu_k[W](D)=\mu_k[U](D)$. Using the collar and locality near $P$, we get
\[
 (1-\epsilon)^k\mu_k[\phi](P)=\mu_k[W](P)
 \le\mu_k[W](\Omega)=\mu_k[U](\Omega).
\]
Taking the supremum over $\phi$ and letting $\epsilon\downarrow0$ proves
the capacity identity.

Since $U=v-1$ is smooth near $\partial D$, $N(U_a)\to N(v)$ uniformly
there. The preceding flux identity and $\operatorname{div}N(v)=0$ in
$D\setminus P$ yield
\[
 k\mu_k[U](\Omega)=\int_{\partial D}N(v)\cdot\nu_D\dd S
 =\int_{\partial P}N(v)\cdot\nu_P\dd S .
\]
The last sign follows because the outer normal of $D\setminus P$ along
$\partial P$ is $-\nu_P$. On $\partial P$ we have $Dv=|Dv|\nu_P$.
In principal directions, differentiating the constant boundary value
twice shows that $D^2v|_{\nu_P^\perp}=|Dv|\diag(\kappa)$. Differentiation
of $\sigma_k$ in the normal entry now yields
\[
 N(v)\cdot\nu_P
 =|Dv|\,\sigma_{k-1}(D^2v|_{\nu_P^\perp})
 =|Dv|^k\sigma_{k-1}(\kappa).
\]
This proves \eqref{eq:flux}.
\end{proof}

Return to $L=\overline B_R$ and write $P(t)=\{v\le t\}$. For $0<t<1$,
Proposition~\ref{prop:ring} ensures that $P(t)$ has a smooth, positively curved boundary
$\partial P(t)$ and $P\Subset\operatorname{int}P(t)\Subset B_R$.
By uniqueness, the solutions on $B_R\setminus P(t)$ and
$\operatorname{int}P(t)\setminus P$ are $(v-t)/(1-t)$ and $v/t$,
respectively. The flux of $N(v)$ across $\partial P(t)$ equals its flux
across $\partial P$, with both normals pointing out of the respective
sublevel sets. Since $N(av+b)=a^kN(v)$ for $a>0$, applying
Lemma~\ref{lem:flux} to the two rings yields
\begin{equation}\label{eq:bothlayers}
 C_R(P(t))=(1-t)^{-k}C_R(P),\qquad
 C(P,\operatorname{int}P(t))=t^{-k}C_R(P).
\end{equation}
The first identity extends to $t=0$. It determines the capacity of
exterior sublevel sets. The second controls the limit of $M_R$ in
Lemma~\ref{lem:limit}.

\subsection{Balls of equal capacity and a reflection estimate}\label{sec:radius}
For $1\le k<n$ use the notation of Section~\ref{sec:branch}.
On $\partial B_s$ the radial
solution satisfies $v_\nu=d_\beta s^{\beta-1}/(G(R)-G(s))$ and
$\sigma_{k-1}(\kappa)=\binom d{k-1}s^{1-k}$. Since $k\beta=2k-n$,
\eqref{eq:flux} gives
\begin{equation}\label{eq:ball}
 C_R(\overline B_s)=c_{n,k}(G(R)-G(s))^{-k},\qquad 0<s<R.
\end{equation}
As $R\to\infty$ with $s>0$ fixed, $C_R(\overline B_s)$ tends to
$c_{n,k}s^q$ for $2k<n$ and to zero for $2k\ge n$. In the latter range, monotonicity implies $\HessCap_k(E)=0$
for every compact set $E$.

For a smooth uniformly convex $P\Subset B_R$ containing the origin in its
interior, let $P(t)$ be the ring sublevel set of Lemma~\ref{lem:incl}.
For $0\le t<1$ there is a unique concentric ball of the same relative
capacity, by \eqref{eq:ball} and comparison with enclosing and enclosed
balls. Its radius $\rho_R(P,t)$ satisfies, by \eqref{eq:bothlayers},
\begin{equation}\label{eq:radius}
 G(\rho_R(P,t))=G(R)-(1-t)A_R(P),\qquad
 A_R(P)=\big(c_{n,k}/C_R(P)\big)^{1/k}.
\end{equation}
\begin{lemma}\label{lem:reflection}
Let $1\le k<n$ and let $P$ be as above with $P\subset B_D$. For
$0\le t<1$ and $\nu\in\Sph$ we have
\begin{equation}\label{eq:reflection}
 |h_{P(t)}(\nu)-\rho_R(P,t)|\le2D .
\end{equation}
\end{lemma}
\begin{proof}
Let $r_-,r_+$ be the concentric inradius and circumradius of $P(t)$.
By monotonicity, $\rho_R(P,t)$ and $h_{P(t)}(\nu)$ both belong to
$[r_-,r_+]$. We show that $r_+-r_-\le2D$.

If $x,y\in B_R$ and $|y|-|x|>2D$, their perpendicular bisector is at
distance
\[
 \frac{|y|^2-|x|^2}{2|y-x|}\ge\frac{|y|-|x|}{2}>D
\]
from the origin. Reflection $z\mapsto z^*$ across this plane maps the
cap of $B_R$ containing $y$ into $B_R$. The cap is disjoint from $P$.
Remove the reflection of $P$ from the cap and compare $v(z^*)$ with
$v(z)$ on the remaining domain. They agree on the plane, the first
vanishes on the reflected inner boundary, and the second equals one on
the outer sphere. Comparison yields $v(x)\le v(y)$, which also holds
when $x\in P$. Choose $y\in\partial P(t)$ with $|y|=r_+$. If $r_+>2D$,
then $B_{r_+-2D}\subset P(t)$, so $r_+-r_-\le2D$. Otherwise the bound
is immediate.
\end{proof}

\subsection{Passage from relative to absolute capacity}\label{sec:absolutebm}
\begin{proof}[Proof of the inequality in Theorem~\ref{th:bm}]
Assume $2k<n$. Suppose first that $P_0,P_1$ are smooth uniformly convex
bodies with the origin in their interiors. Let $P_\theta=\av{P_i}$,
choose $D$ with $P_0,P_1\subset B_D$, and use a common outer ball $B_R$.
Since $G(s)=-s^{-\alpha}$, \eqref{eq:radius} reads
\[
 \rho_R(P,t)=\left[R^{-\alpha}
 +(1-t)\left(\frac{c_{n,k}}{C_R(P)}\right)^{1/k}\right]^{-1/\alpha}.
\]
By \eqref{eq:reflection} and \eqref{eq:ringmix}, for $R>D$ and $0\le t<1$,
\[
 \rho_R(P_\theta,t)+2D\ \ge h_{P_\theta(t)}(\nu)
 \ge\av{h_{P_i(t)}(\nu)}\ \ge\av{\rho_R(P_i,t)}-2D .
\]
Fix $t<1$ and first let $R\to\infty$. By \eqref{eq:radius} the radius converges to
$(1-t)^{-1/\alpha}(\HessCap_k(P)/c_{n,k})^{1/q}$. Multiplying both sides by $(1-t)^{1/\alpha}$ yields
\[
 (\HessCap_k(P_\theta)/c_{n,k})^{1/q}
 \ge\av{(\HessCap_k(P_i)/c_{n,k})^{1/q}}-4D(1-t)^{1/\alpha}.
\]
Letting $t\uparrow1$ eliminates the error and proves \eqref{eq:bm}.

For general convex bodies, translate each separately so that the origin lies in its interior.
Smoothing the support functions by rotations and adding a small ball produces smooth uniformly convex
approximations with $(1-\eta_m)K_i\subset P_{i,m}\subset(1+\eta_m)K_i$, where $\eta_m\downarrow0$.
The same inclusions hold for the weighted sum. Monotonicity and homogeneity of degree $q$ allow us to
pass to the limit in \eqref{eq:bm}.

For arbitrary nonempty compact convex sets, apply the result to
$K_i+\eta\overline B_1$. Since $\av{K_i+\eta\overline B_1}=K_\theta+\eta\overline B_1$,
Lemma~\ref{lem:decreasing} gives \eqref{eq:bm} as $\eta\downarrow0$.
\end{proof}
\subsection{Existence of the renormalized radius}\label{sec:limit}
\begin{lemma}\label{lem:limit}
Let $n/2\le k<n$. The limit $M(K)$ in Theorem~\ref{th:renorm} exists for
every convex body. The radius $\mathcal R$ is monotone under inclusion,
translation invariant and homogeneous of degree one. If $K_m$ and $K$
are convex bodies, $K_m\to K$ in the Hausdorff metric and
$R_m\to\infty$, then $M_{R_m}(K_m)\to M(K)$.
\end{lemma}
\begin{proof}
For a smooth uniformly convex body with
$\overline B_r\subset K\subset B_D$, \eqref{eq:ball} and monotonicity
give $G(r)\le M_R(K)\le G(D)$. Suppress the argument $K$. By
\eqref{eq:radius} and Lemma~\ref{lem:reflection},
\[
 G(\rho_R(t))=M_R+tA_R,\qquad |h_{K_R(t)}-\rho_R(t)|\le 2D,
\]
where $K_R(t)$ is the sublevel set for the ring with outer ball $B_R$. Fix $S>3D$, take $R>S+2D$ and
choose $t=(G(S)-M_R)/A_R\in(0,1)$ so that $\rho_R(t)=S$. By the second identity in
\eqref{eq:bothlayers} the inner ring has capacity $t^{-k}C_R(K)$. Equivalently,
$tA_R=(c_{n,k}/C(K,\operatorname{int} K_R(t)))^{1/k}$. The inclusions
$B_{S-2D}\subseteq\operatorname{int}K_R(t)\subseteq B_{S+2D}$ and monotonicity in the outer domain
imply
\[
 A_{S-2D}\le tA_R=G(S)-M_R\le A_{S+2D}.
\]
The function $S\mapsto A_S$ is nondecreasing, and $A_S=G(S)-M_S=o(S)$. For every fixed $S>3D$ the
preceding estimate implies
\[
 \limsup_{R\to\infty}M_R-\liminf_{R\to\infty}M_R
 \le A_{S+2D}-A_{S-2D}.
\]
Set $S_i=S_0+4Di$. The average of the right-hand sides over $i=0,\dots,N-1$ is
$(A_{S_{N-1}+2D}-A_{S_0-2D})/N\to0$. This proves existence of the limit.

For a translation by $z$, inclusion of the outer balls gives
\[
 A_{R-|z|}(K)\le A_R(K+z)\le A_{R+|z|}(K).
\]
Since $G(R\pm |z|)-G(R)\to0$, existence of a limit for $K$ implies
existence of the same limit for $K+z$. This removes the restriction
on the origin. Scaling in \eqref{eq:capacity} yields, for $c>0$,
\[
 M_R(cK)=
 \begin{cases}
 M_{R/c}(K)+\log c,&\beta=0,\\
 c^\beta M_{R/c}(K),&\beta>0.
 \end{cases}
\]
These finite-radius identities hold for arbitrary convex bodies.

For a general $K$ with the origin in its interior choose smooth uniformly
convex $P_m$ such that $(1-\eta_m)P_m\subset K\subset(1+\eta_m)P_m$,
where $\eta_m\downarrow0$. For fixed $m$, monotonicity of $M_R$ bounds
the lower and upper limits for $K$ between $M((1-\eta_m)P_m)$ and
$M((1+\eta_m)P_m)$. The difference tends to zero by scaling and common
ball bounds on the $P_m$. This proves existence for all $K$ by translation.
The same bounds show $M(K)>0$ if $\beta>0$. Applying $G^{-1}$ proves
the three stated properties of $\mathcal R$.

Finally, choose $z\in\operatorname{int}K$ and $r>0$ such that
$\overline B_r\subset K-z$. Write $E=K-z$, $E_m=K_m-z$ and
$\eta_m=d_H(K_m,K)/r$, where $d_H$ denotes the Hausdorff distance.
On $\Sph$ we have $|h_{E_m}-h_E|\le r\eta_m\le\eta_m h_E$. By convexity,
\[
 (1-\eta_m)E\subseteq E_m\subseteq(1+\eta_m)E
\]
for all sufficiently large $m$. For any $S_m\to\infty$ the scaling
identities above give $M_{S_m}((1\pm\eta_m)E)\to M(E)$, since
$S_m/(1\pm\eta_m)\to\infty$ and $\eta_m\to0$. Monotonicity thus yields
$M_{S_m}(E_m)\to M(E)$. Taking $S_m=R_m\pm |z|$ in the outer-ball
comparison for $E_m+z$ and using $G(R_m\pm |z|)-G(R_m)=o(1)$, we obtain
$M_{R_m}(K_m)\to M(E)=M(K)$.
\end{proof}

\subsection{Concavity of the renormalized radius}\label{sec:radiusbm}
\begin{proof}[Proof of the inequality in Theorem~\ref{th:renorm}]
Let $n/2\le k<n$. By Lemma~\ref{lem:limit}, $\mathcal R$ is well defined,
monotone under inclusion, translation invariant and homogeneous of degree one.
First take smooth uniformly convex $K_0,K_1$ and translate them so that
they contain the origin in their interiors and lie in a common $B_D$.
For $i=0,1,\theta$ use the same outer ball $B_R$. Fix a ring level
$0<t<1$ and abbreviate $\rho_{R,i}=\rho_R(K_i,t)$, $M_i=M(K_i)$.
Equations \eqref{eq:ringmix}, \eqref{eq:radius} and \eqref{eq:reflection}
imply
\[
 \rho_{R,\theta}\ge\av{\rho_{R,i}}-4D,\qquad
 G(\rho_{R,i})=tG(R)+(1-t)M_R(K_i).
\]
For $\beta=0$ divide by $R^t$ and let $R\to\infty$ to obtain
$e^{(1-t)M_\theta}\ge\av{e^{(1-t)M_i}}$.
Letting $t\downarrow0$ proves \eqref{eq:renorm}.
For $0<\beta<1$ a Taylor expansion gives
\[
 \rho_{R,i}=t^{1/\beta}R+
 \frac{1-t}{\beta}t^{1/\beta-1}R^{1-\beta}M_R(K_i)+o(R^{1-\beta}).
\]
The leading terms cancel, and $4D/R^{1-\beta}\to0$. Dividing by
$\beta^{-1}(1-t)t^{1/\beta-1}R^{1-\beta}$ and passing to the limit
yields $M_\theta\ge\av{M_i}$.

To recover concavity of the radius, let $r_i=\mathcal R(K_i)$ for $i=0,1$,
$s=\av{r_i}>0$ and $\lambda=\theta r_1/s$. Both $\lambda$ and
$1-\lambda=(1-\theta)r_0/s$ are positive. We have
\begin{equation}\label{eq:unit}
 E_i=K_i/r_i,\qquad E_\lambda=(1-\lambda)E_0+\lambda E_1=K_\theta/s.
\end{equation}
For $\beta>0$, $M(E_0)=M(E_1)=1$. Applying the inequality for $M$
at weight $\lambda$ yields $M(E_\lambda)\ge1$, hence
$\mathcal R(K_\theta)\ge s$. This proves the desired estimate for
smooth uniformly convex bodies in both cases.

For arbitrary convex bodies, approximate the two summands by smooth
uniformly convex bodies and take their weighted sum. Once an interior
point of the limit is placed at the origin, each approximating body lies
between two dilates of its limit with factors tending to one. Monotonicity
and homogeneity of $\mathcal R$ imply convergence of the radii, so
\eqref{eq:renorm} follows by passage to the limit.
\end{proof}

\section{Exterior potentials, far-field estimates and boundary flux}\label{sec:ext}
\subsection{Exterior potentials and sublevel sets}\label{sec:levels}
For $1\le k<n$ write $I_k=(0,t_\infty)$, so that $t_\infty=1$ if
$2k<n$ and $t_\infty=\infty$ otherwise.
\begin{proposition}\label{prop:ext}
For any convex body $K$ and $1\le k<n$, problem \eqref{eq:ext} with
\eqref{eq:infty} has a unique admissible viscosity solution $u=u_K$.
The map $t\mapsto K(t)$ is continuous on $[0,t_\infty)$ in the Hausdorff
metric. For $t\in I_k$ we have $\{u=t\}=\partial K(t)$ and
\begin{equation}\label{eq:levels}
 \begin{aligned}
 \HessCap_k(K(t))&=(1-t)^{-k}\HessCap_k(K) &&(2k<n),\\
 M(K(t))&=M(K)+t &&(2k\ge n).
 \end{aligned}
\end{equation}
For any two convex bodies the inclusion \eqref{eq:layer} holds.
\end{proposition}
\begin{proof}
Translate so that $0\in\operatorname{int}K$. Take smooth uniformly convex
bodies $P_m\to K$ with $\overline B_r\subset P_m\subset B_D$ and radii
$R_m>\max\{1,D\}$ tending to infinity. Let $\widehat v_m$ solve the ring
problem in $B_{R_m}\setminus P_m$ with boundary values $0,1$, extended
by zero on $P_m$. Put
\[
 H_m=\begin{cases}1,&2k<n,\\G(R_m),&2k\ge n,\end{cases}
 \qquad v_m=H_m\widehat v_m,\qquad
 P_m(t)=\{v_m\le t\},\qquad h_m(\nu,t)=h_{P_m(t)}(\nu).
\]
The outer value $H_m$ is common to all inner bodies. For $2k\ge n$,
$A_{R_m}(P_m)/H_m=1-M_{R_m}(P_m)/H_m\to1$ by Lemma~\ref{lem:limit}.
For $2k<n$ choose $\eta_m\downarrow0$ with
$(1-\eta_m)K\subset P_m\subset(1+\eta_m)K$. By scaling,
\[
 (1-\eta_m)^q C_{R_m/(1-\eta_m)}(K)
 \le C_{R_m}(P_m)\le (1+\eta_m)^q C_{R_m/(1+\eta_m)}(K).
\]
Thus $C_{R_m}(P_m)\to\HessCap_k(K)$. This argument applies to any Hausdorff convergent sequence of convex
bodies containing a common interior ball.

For $s=r,D$, let $V_{m,s}$ vanish in $\overline B_s$ and equal
$H_m(G(|x|)-G(s))/(G(R_m)-G(s))$ outside this ball in $B_{R_m}$.
By comparison $V_{m,D}\le v_m\le V_{m,r}$. Locally uniformly for $|x|\ge s$,
\[
 V_{m,s}(x)\longrightarrow V_s(x)=
 \begin{cases}1-(s/|x|)^\alpha,&2k<n,\\
 G(|x|)-G(s),&2k\ge n .
 \end{cases}
\]
In particular $v_m$ is uniformly bounded on each fixed ball for large $m$.
By Lemma~\ref{lem:flux} its zero extension is nonnegative and subharmonic.
If $p\in\partial P_m$, the volume of
$P_m\cap B_{\ell/4}(p)$ is at least $c\ell^n$ for all sufficiently small $\ell>0$. Indeed, take
convex combinations of $p$ and points of $B_r$ with weight $\ell/[8(D+r)]$ on the latter. For
$x\in B_{\ell/4}(p)$ the submean inequality on $B_{\ell/2}(x)$ yields
\[
 \sup_{B_{\ell/4}(p)}v_m\le(1-c')\sup_{B_\ell(p)}v_m .
\]
Iteration yields a modulus independent of $m$ and of the boundary point, namely
$\sup_{B_\ell(p)}v_m\le C\ell^\gamma$ for some $\gamma>0$, since
the initial supremum is bounded on a fixed ball containing all the
boundary neighborhoods. Fix $S>D$. The lower radial bound implies
$\min_{\partial B_S}v_m\ge V_D(S)/2=:c_S>0$ for large $m$,
where $V_D(S)$ denotes the value at radius $S$.
At $p\in\partial P_m$ use $c_S(x-p)\cdot\nu_{P_m}(p)/(S+D)$ as a lower barrier. For an exterior point
$x$ in the ball take the nearest point of $P_m$ as $p$ to obtain $v_m(x)\ge c_S\,\dist(x,P_m)/(S+D)$.

Fix $0<a<b<b'<t_\infty$. For large $m$ we have $b'<H_m$.
By the boundary modulus, there is a $\delta_a>0$ such that $P_m+\delta_a\overline B_1\subset P_m(a)$.
Choose $S>D$ with $V_D(S)>b'$. The radial comparison bounds $P_m(b')$
by $B_S$ for large $m$. Since $h_{m,tt}>0$ by \eqref{eq:support}
after rescaling the level, for $a\le t\le b$ we have
\begin{equation}\label{eq:slopes}
 \frac{\delta_a}{b}\le\frac{h_m(\nu,t)-h_m(\nu,0)}t\le h_{m,t}(\nu,t)
 \le\frac{h_m(\nu,b')-h_m(\nu,t)}{b'-t}\le C_{b,b'} .
\end{equation}
Thus $C_{b,b'}^{-1}\le|Dv_m|=1/h_{m,t}\le b/\delta_a$.

On compact subsets of the exterior the affine lower barriers and the
upper radial bound keep $v_m$ in a compact subinterval of $I_k$.
The gradient estimates there and the boundary modulus yield a locally
uniformly convergent subsequence of the zero extensions. Its limit $u$
vanishes on $K$, is positive outside and solves \eqref{eq:ext} by
viscosity stability~\cite[Section 6]{cil}. The bounds by $V_D,V_r$
imply \eqref{eq:infty}. Uniqueness then ensures convergence of the
whole sequence.

To prove convergence of the sublevel sets we use radial monotonicity. Between the levels considered
above we have $x\cdot Dv_m=h_m/h_{m,t}\ge r/C_{b,b'}$. Every compact segment of a ray lying in the
exterior is contained in a common band of positive levels for all sufficiently large indices.
Integrating the lower bound for the radial derivative and passing to the uniform limit yields
\[
 u(r_2\nu)-u(r_1\nu)\ge c\log(r_2/r_1)>0\qquad(r_2>r_1).
\]
Here $c$ may depend on the segment. Thus $u$ increases strictly along
each ray from the chosen interior point once the ray leaves $K$. In
particular, every point with $u=t$ is approached along such a ray by
points on either side of the level. By continuity,
$\{u=t\}=\partial K(t)$ for $t\in I_k$. This identity is preserved under
translation. By Theorem~\ref{th:level}, $K(t)$ is convex.
At each fixed $t\in I_k$ comparison with the ball potentials places all the corresponding sublevel sets
in a common bounded ball. Uniform convergence implies
$K(t-\varepsilon)\subset P_m(t)\subset K(t+\varepsilon)$ for all sufficiently large $m$. Strict
radial increase makes $\{u<t\}$ dense in $K(t)$. Thus both bounding sets converge in the Hausdorff
metric as $\varepsilon\downarrow0$ to $K(t)$. At the endpoint, as $t\downarrow0$, the identity
$\bigcap_{t>0}K(t)=K$ and compactness of the decreasing family imply continuity.

For two bodies use the same $R_m,H_m$ and approximate the third body
by $\av{P_{i,m}}$. Applying \eqref{eq:ringmix} at the common ring level
$t/H_m$ and passing to the Hausdorff limit proves \eqref{eq:layer}.
Uniqueness makes the exterior potentials commute with translations, so
we may translate the two initial bodies separately and their combination
by the weighted translation.

For $t\in I_k$ and $m$ large, the first identity in
\eqref{eq:bothlayers} reads
\[
 C_{R_m}(P_m(t))=(1-t/H_m)^{-k}C_{R_m}(P_m).
\]
For $2k<n$ the scaling argument above gives the first line of
\eqref{eq:levels}. For $2k\ge n$, taking inverse $k$th roots yields
\[
 M_{R_m}(P_m(t))=M_{R_m}(P_m)+t\,A_{R_m}(P_m)/H_m .
\]
Lemma~\ref{lem:limit} applies to both convergent sequences of bodies.
The ratio tends to one, proving the second line of \eqref{eq:levels}.
\end{proof}

For later use, consider the effect of a dilation and a translation on the
level parameter. If $c>0$ and $z\in\R^n$, then
\[
 u_{cK+z}(x)=c^{\max\{\beta,0\}}u_K((x-z)/c),\qquad
 (cK+z)(t)=cK\big(t/c^{\max\{\beta,0\}}\big)+z .
\]
Indeed, the expression on the right in the first identity solves
\eqref{eq:ext} for $cK+z$. For $\beta<0$ the limit at infinity remains
one. For $\beta=0$ the logarithm changes by a bounded term, whereas
for $\beta>0$ the factor $c^\beta$ restores the coefficient of
$|x|^\beta$ in \eqref{eq:infty}. Uniqueness proves the formula.
Thus homotheties preserve the level parameter for $2k\le n$ and
rescale it for $2k>n$.

\subsection{Far-field asymptotics and uniform estimates}\label{sec:far}
Let $u$ be the exterior potential of an arbitrary convex body $K$,
as in Proposition~\ref{prop:ext}. For $2k<n$ and smooth, star-shaped,
$(k-1)$-convex domains, Xiao~\cite[(1.3), Theorem 1.2 and Lemma 6.2]{xiao}
established $C^2$ asymptotics at infinity. In our normalization,
$(1-u(Lx))/|Lx|^\beta$ converges to a positive constant in
$C^2_{\rm loc}(\R^n\setminus\{0\})$ as $L\to\infty$.
For convex bodies, comparison with balls of equal capacity identifies
this constant in terms of $\HessCap_k(K)$ when $2k<n$ and gives the
corresponding profiles for $2k\ge n$. The comparison requires no
regularity of $\partial K$.
We then bound the Hessians of the approximating potentials and their
inverses on a common level near infinity.
\begin{lemma}\label{lem:far}
For $1\le k<n$ define the increasing radial profile
\[
 \phi_K(r)=
 \begin{cases}
  1-A r^\beta,\quad A=(\HessCap_k(K)/c_{n,k})^{1/k}, &\beta<0,\\
  G(r)-M(K), &\beta\ge0 .
 \end{cases}
\]
Then $u(x)=\phi_K(|x|)+O(|x|^{\beta-1})$ uniformly as $|x|\to\infty$.
Set $b_L=\phi_K(L)$ and
\[
 f(x)=L^{-\beta}(\phi_K(L|x|)-b_L)
 =\begin{cases}
 A(1-|x|^\beta),&\beta<0,\\
 \log|x|,&\beta=0,\\
 |x|^\beta-1,&\beta>0.
 \end{cases}
\]
For every compact $E\Subset\R^n\setminus\{0\}$, the rescaled solutions
are smooth on a fixed neighborhood of $E$ for all sufficiently large
$L$ and satisfy
\begin{equation}\label{eq:far}
 \|L^{-\beta}(u(L\,\cdot)-b_L)-f\|_{C^2(E)}\longrightarrow0 .
\end{equation}
There exists $b_*\in I_k$ such that $u$ is smooth and $|Du|>0$ on
$\{b_*<u<t_\infty\}$, and every level hypersurface in this region
has strictly positive principal curvatures.
\end{lemma}
\begin{proof}
Assume first $0\in\operatorname{int}K$ and $K\subset B_D$. At each fixed
$t\in I_k$, let $\rho_m=\rho_{R_m}(P_m,t/H_m)$ for the approximations in
Proposition~\ref{prop:ext}. Formula \eqref{eq:radius} yields
\[
 G(\rho_m)=
 \begin{cases}
 -R_m^{-\alpha}-(1-t)A_{R_m}(P_m),&\beta<0,\\
 M_{R_m}(P_m)+t\,A_{R_m}(P_m)/H_m,&\beta\ge0.
 \end{cases}
\]
For $\beta<0$ the limit is $-(1-t)/A$, and for $\beta\ge0$ it is
$M(K)+t$. Thus $\rho_m\to\rho(t)=\phi_K^{-1}(t)$. By
Lemma~\ref{lem:reflection}, $|h_{K(t)}(\nu)-\rho(t)|\le2D$. Consequently
$\overline B_{\rho(t)-2D}\subset K(t)\subset\overline B_{\rho(t)+2D}$
when $\rho(t)>2D$.
For an arbitrary choice of origin, fix $a\in\operatorname{int}K$ and
choose $D_a$ so that $K-a\subset B_{D_a}$. Apply these inclusions to
$K-a$ and translate back. By translation invariance of the profile the
radius $\rho(t)$ is unchanged. With $C=2D_a+|a|$ we obtain
\[
 \overline B_{\rho(t)-C}\subset K(t)\subset\overline B_{\rho(t)+C}
 \qquad\text{whenever }\rho(t)>C .
\]
Take $t=u(x)$ for large $|x|$. By Proposition~\ref{prop:ext},
$x\in\partial K(t)$, so $\big||x|-\rho(u(x))\big|\le C$.
Since $\phi_K'(r)=O(r^{\beta-1})$, the mean value theorem yields the
claimed error. In particular it tends to zero also for $\beta\ge0$,
because $\beta<1$.

Choose open annuli $E\Subset V_E\Subset E'\Subset\R^n\setminus\{0\}$.
For large $L$ let $U_L(x)=L^{-\beta}(u(Lx)-b_L)-f(x)$ on $E'$.
The error estimate implies $\|U_L\|_{C^0(\overline E')}=O_{E'}(L^{-1})$.
By positive homogeneity and a change of variables in the viscosity
equation, $U_L$ satisfies
\[
 \mathcal G(D^2U_L,x)=0,\qquad
 \mathcal G(N,x)=\mathcal F_k(D^2f(x)+N).
\]
By Section~\ref{sec:pre}, $\mathcal G$ is degenerate elliptic on the whole space of symmetric
matrices. Set $r=|x|$ and $\lambda=f'(r)/r>0$. The spectrum of $D^2 f$ consists of $d$ copies of
$\lambda$ and one eigenvalue $-(n-k)\lambda/k$. By the radial formula in Section~\ref{sec:ring} and
Lemma~\ref{lem:spec} we have $\mathcal G(0,x)=0$ and $D_N\mathcal G(0,x)>0$. By compactness,
independently of $L$ we can choose $\delta>0$ so that $\mathcal G$ is smooth and uniformly elliptic
for $\|N\|\le2\delta$ and $x\in\overline E'$, with uniformly bounded second derivatives in $N,x$. For
$\|M\|,\|N\|\le\delta$ and $N\ge0$, integration along $M+\tau N$ gives the uniform ellipticity bounds
for increments.

Take a finite cover by balls $B_{r/2}(x_*)$ of $\overline V_E$, with $B_r(x_*)\Subset E'$ and all
radii fixed. In $B_1$ put
\[
 V_L(z)=r^{-2}U_L(x_*+rz),\qquad
 G_*(N,z)=\mathcal F_k(D^2f(x_*+rz)+N).
\]
Since $D_z^2V_L=D_x^2U_L(x_*+rz)$, we have $G_*(D^2V_L,z)=0$ and $G_*(0,z)=0$. Global degenerate
ellipticity, uniform ellipticity near the zero matrix, and the zero solution together with the local
$C^2$ bounds verify hypotheses H1, H2 and H4 of Savin~\cite[Theorem 1.3]{savin}, respectively. Take the
smallest of the perturbation thresholds for the finite cover. Since $\|V_L\|_\infty\to0$, on each
$B_{1/2}$ we obtain a uniform $C^{2,\gamma}$ bound. Compactness and zeroth-order convergence imply
$\|U_L\|_{C^2(\overline V_E)}\to0$. Once $\|D^2U_L\|_{C^0(\overline V_E)}<\delta$, the equation is in
the smooth uniformly elliptic regime, and interior Schauder estimates give $U_L\in C^\infty(V_E)$.

Take $b=b_L$, so that $\rho(b)=L$. The inclusions above give
\[
 \overline B_{L-C}\subset K(b)\subset\overline B_{L+C}.
\]
Thus the entire rescaled level hypersurface
$L^{-1}\partial K(b)$ lies in $1/2<|x|<2$ for all sufficiently large $L$.
By \eqref{eq:far}, $f+U_L$ converges in $C^2$ on the closed annulus to $f$, whose
radial derivative is bounded below by a positive constant and whose values
on the inner and outer spheres have opposite signs. For large $L$ each ray
therefore meets the zero set of $f+U_L$ exactly once in the annulus.
By the implicit function theorem, the zero set is a smooth radial graph
that converges in $C^2$ to the unit sphere. Its principal curvatures are consequently positive.
Choose $L_0$ so large that $b_*=\phi_K(L_0)\in I_k$ and all these
estimates hold for every $L\ge L_0$. Given $b_*<t<t_\infty$, take
$L=\phi_K^{-1}(t)$. The entire level $\{u=t\}$ lies in the open annulus
$L/2<|x|<2L$, where $u$ is smooth and
\[
 \partial_r u(Lx)=L^{\beta-1}\partial_r(f+U_L)(x)>0
 \qquad (1/2<|x|<2).
\]
This proves all three assertions with the same threshold $b_*$.
\end{proof}

\begin{shortremark}\interlinepenalty=10000
\hypertarget{plane.capacity}{Let $n=2$ and $k=1$.} For any convex body
$K$, the positive Green function $G_K$ of $\R^2\setminus K$ with pole at
infinity vanishes continuously on $\partial K$ and satisfies
\[
 G_K(x)=\log|x|-\log\operatorname{cap}_{\log}(K)+o(1)
 \qquad (|x|\to\infty)
\]
(see Borell~\cite[proof of Theorem 7.2]{borell}, who uses the opposite
sign). Since $\sigma_1(D^2u)=\Delta u$, the zero extension of $G_K$
solves \eqref{eq:ext} with normalization \eqref{eq:infty}. By uniqueness
in Proposition~\ref{prop:ext}, it equals $u_K$. For $\beta=0$,
Lemma~\ref{lem:far} gives $u_K(x)=\log|x|-M(K)+O(|x|^{-1})$. Comparing
constant terms yields \mbox{$\mathcal R(K)=e^{M(K)}=\operatorname{cap}_{\log}(K)$}.
\end{shortremark}

\begin{corollary}\label{cor:far}
Let $v_m=H_m\widehat v_m$ be as in Proposition~\ref{prop:ext}.
Given $\eta>0$ and $t_*\in I_k$, there are $b\in(t_*,t_\infty)$,
$m_0$ and constants $c_b,C_b>0$ independent of $m$ such that on the
whole level $\{v_m=b\}$, for every $m\ge m_0$, we have
\begin{equation}\label{eq:farbounds}
 0<c_b\le |Dv_m|<\eta,\qquad
 \|D^2v_m\|+\|(D^2v_m)^{-1}\|\le C_b .
\end{equation}
\end{corollary}
\begin{proof}
Fix $E=\{1/2\le |x|\le2\}$ and choose $V_E,E'$ as in the proof of
Lemma~\ref{lem:far}. Let $\sigma_{\min}$ denote the least singular value and put
\[
 \lambda_*=\min_E\sigma_{\min}(D^2 f)>0,\qquad
 a_*=\min_E\partial_r f>0,\qquad
 A_*=\max_E\big(|Df|+\|D^2 f\|\big).
\]
Apply the same rescaling to
$U_{L,m}(x)=L^{-\beta}(v_m(Lx)-b_L)-f(x)$. As long as the dilated annulus lies in the approximating ring,
the resulting operator is the same $G_*$, independent of $L,m$. By the same small-perturbation
estimate and interpolation we can first choose $0<\zeta<\min_{\partial E}|f|$ so that whenever
$\|U_{L,m}\|_{C^0(\overline E')}<\zeta$,
\[
 \max_E|DU_{L,m}|<a_*/2,\qquad
 \max_E\|D^2U_{L,m}\|<\lambda_*/2 .
\]
Next choose $L$ so that $\|U_L\|_{C^0(\overline E')}<\zeta/2$, $b=b_L>t_*$ and
$2A_*L^{\beta-1}<\eta$. This is possible since $\beta<1$. With $L$ fixed, for all sufficiently large $m$ the set $L\overline E'$ lies
in the approximating ring and
\[
 \|U_{L,m}-U_L\|_{C^0(\overline E')}
 =L^{-\beta}\|v_m-u\|_{C^0(L\overline E')}<\zeta/2 .
\]
Thus $\partial_r(f+U_{L,m})\ge a_*/2$, and the least singular value of the Hessian is bounded below
by $\lambda_*-\|D^2U_{L,m}\|\ge\lambda_*/2$. The function $L^{-\beta}(v_m(Lx)-b)=f+U_{L,m}$ is
negative on the inner sphere and positive on the outer sphere. Here
$0\in\operatorname{int}P_m$ and the outer ball is centered at $0$, so
$x\cdot Dv_m(x)>0$ throughout the ring. Each ray therefore crosses the
level $b$ exactly once, and the full rescaled hypersurface lies in $E$.
Returning to the original scale yields
\[
 \begin{aligned}
 \tfrac12 a_* L^{\beta-1}\le |Dv_m|&\le 2A_* L^{\beta-1},\\
 \|D^2v_m\|&\le 2A_* L^{\beta-2},\qquad
 \|(D^2v_m)^{-1}\|\le 2L^{2-\beta}/\lambda_* .
 \end{aligned}
\]
These bounds may depend on the fixed value of $L$ and are uniform for $m\ge m_0$.
\end{proof}

\subsection{Absolute capacity and boundary flux}\label{sec:flux}
We pass from the relative flux identity \eqref{eq:flux} to the exterior
problem. Corollary~\ref{cor:far} provides uniform estimates on a common
upper level. To identify the flux on $\partial K$, we also need control
of the gradients up to the inner boundaries of the approximating rings.

\begin{proposition}\label{prop:flux}
Let $1\le k<n/2$ and let $K\subset\R^n$ be a smooth convex body.
Assume that the principal curvatures $\kappa$ with respect to the outer
normal satisfy $\sigma_{k-1}(\kappa)>0$ on $\partial K$. Let $u=u_K$
be the exterior potential of Proposition~\ref{prop:ext} and set $U=u-1$,
so that $U=-1$ on $K$ and $U\to0$ at infinity. Then $DU$ has a continuous
exterior trace on $\partial K$ and
\begin{equation}\label{eq:mz}
 \int_{\partial K}|DU|^k\sigma_{k-1}(\kappa)\dd S=k\HessCap_k(K).
\end{equation}
\end{proposition}
\begin{proof}
Translate so that $0\in\operatorname{int}K$. We derive the trace using
the smooth rings of Proposition~\ref{prop:ext}. If $\gamma_K$ denotes
the gauge of $K$, take
\[
 P_m=\{x:\gamma_K(x)^2+m^{-1}|x|^2\le1\}.
\]
The gauge is convex and smooth off the origin, since radial lines meet
the smooth boundary transversely. The defining function has positive
definite Hessian near the unit level, and its radial derivative is
positive there. The radial parametrizations of $\partial P_m$ converge
smoothly to that of $\partial K$. In particular the curvatures are
uniformly bounded, the boundaries have a common tubular radius and
$\sigma_{k-1}(\kappa_{P_m})\ge c>0$ for large $m$.

Here $H_m=1$. Fix a level $b$ from Corollary~\ref{cor:far} and consider
$0<v_m<b$. The Hessians and gradients on the upper boundary are uniformly
bounded by \eqref{eq:farbounds}. On $\partial P_m$, the affine barriers
from Section~\ref{sec:levels} provide a uniform positive lower bound on the
normal derivative. Interior tangent balls of a common radius and the
annular upper barriers in Proposition~\ref{prop:ring} supply an upper bound.
The maximum principle applied to each first derivative yields a uniform
gradient bound between these boundaries. The boundary modulus in
Section~\ref{sec:levels} ensures that a fixed exterior collar of
$\partial P_m$ lies below level $b$.

We specify why the inner boundary estimates in
Proposition~\ref{prop:ring} are uniform even if the least principal
curvature of $\partial P_m$ tends to zero. The tangential block is
$A=(v_m)_\nu\,\mathrm{II}_{P_m}$, so $|A|\le C$ and
$\sigma_{k-1}(A)\ge c'>0$. For the outer distance $r$ to $P_m$ the
eigenvalues of $D^2(r+r^2)$ at the boundary are $(\kappa_{P_m},2)$.
For $1\le i\le k$ their $i$th symmetric function is
$\sigma_i(\kappa_{P_m})+2\sigma_{i-1}(\kappa_{P_m})$, uniformly positive
by convexity, compactness and the bound on $\sigma_{k-1}$. These matrices
stay in a fixed compact subset of $\Gamma_k$ on a smaller common collar.
Thus the barrier $v_m-a(r+r^2)$ and the infinitesimal rigid motions in
that proof yield uniform mixed derivative bounds. The normal entry is
bounded by the block formula there, since its denominator is
$\sigma_{k-1}(A)$. For each fixed $m$ the linearization is elliptic up to
both boundaries. Applying the maximum principle to $(v_m)_{ee}$ for
each constant unit vector $e$, and using $\Delta v_m\ge0$, gives
$\sup_{0<v_m<b}|D^2v_m|\le C$ with $C$ independent of $m$.

Let $p_m(\xi)$ be the radial parametrizations above and
$\nu_m(\xi)$ their outer normals. In the common collar use coordinates
$x=p_m(\xi)+r\nu_m(\xi)$, $0\le r\le r_*$.
The pulled-back functions are uniformly $C^{1,1}$ by the preceding
estimates. They converge uniformly to the pullback of $u$ by the limiting
coordinates, by Proposition~\ref{prop:ext}. Compactness in $C^1$ and
uniqueness of the limit imply uniform convergence of their first
derivatives, including at $r=0$. The coordinate differentials and their
inverses converge uniformly in local charts. Thus the exterior trace
exists and $Dv_m(p_m(\xi))\to Du(p(\xi))$ uniformly.
Lemma~\ref{lem:flux} now yields
\[
 k\HessCap_k(K)=\lim_{m\to\infty} k C_{R_m}(P_m)
 =\lim_{m\to\infty}\int_{\partial P_m}|Dv_m|^k
      \sigma_{k-1}(\kappa_{P_m})\dd S
 =\int_{\partial K}|DU|^k\sigma_{k-1}(\kappa)\dd S .
\]
The first limit follows from the scaling bounds in Proposition~\ref{prop:ext}
and the last from smooth convergence of the surfaces and the trace estimate.
\end{proof}

Replacing $\sigma_{k-1}$ in \eqref{eq:mz} by the normalized curvature
$\sigma_{k-1}/\binom{n-1}{k-1}$ divides the right-hand side by the same
binomial coefficient. For $K=a+\overline B_s$, substituting $|DU|=\alpha/s$
and $\kappa_i=1/s$ in \eqref{eq:mz} gives \mbox{$\HessCap_k(K)=c_{n,k}s^{n-2k}$},
as in \eqref{eq:ball}.

\section{Local regularity in directions with a unique support point}\label{sec:local}

\begin{proposition}\label{prop:local}
Let $1\le k<n$ and let $u$ be the normalized exterior potential of a
convex body $K$. Then $u\in C^{1,1}_{\rm loc}(\R^n\setminus K)$ and
$|Du|>0$ in $\R^n\setminus K$. If $F_K(\nu)$ is a singleton, so is
$F_{K(t)}(\nu)$ for every $t\in I_k$. Near this support point the level
hypersurface is smooth and all its principal curvatures are positive.
The support function $h(\xi,\tau)=h_{K(\tau)}(\xi)$ is smooth near
$(\nu,t)$ and satisfies $X_h>0$, $h_\tau>0$ and \eqref{eq:support} there.
\end{proposition}

For an arbitrary convex body, we use the approximations $v_m$ from
Proposition~\ref{prop:ext}. Corollary~\ref{cor:far} bounds $D^2v_m$
and its inverse on a fixed upper level. We apply the maximum principle
twice to extend these bounds to lower levels. In the original
coordinates we bound $D^2v_m$ between any two fixed positive levels.
In gradient coordinates we bound its inverse locally, using uniqueness
of the initial support point to separate the gradient in question
from the image of the inner boundary. In Section~\ref{sec:positive}
we prove Proposition~\ref{prop:local} and deduce Theorem~\ref{th:strict}.

\subsection{A maximum principle estimate for complementary orders}\label{sec:max}
We use the following calculation twice, first for $l=k$ in the original
variables and then for $l=j=n-k$ in gradient coordinates. In both cases
the Hessian has exactly one negative eigenvalue. For interior estimates
on solutions of quotient equations with positive definite Hessian,
see Lu and Tsai~\cite{lu}.
\begin{lemma}\label{lem:maximum}
\interlinepenalty=10000
Let $1\le l\le d$, let $\sigma_l(D^2w)=0$ for a smooth function $w$,
and suppose $W=D^2w$ has eigenvalues
$\lambda_1\ge\cdots\ge\lambda_d>0>-\mu$. In an eigenframe let
$f_i=\partial\sigma_l/\partial W_{ii}$, $a_i=f_i/f_n$ and
$\mathcal L=f_n^{-1}D\sigma_l(W):D^2=\sum_i a_i\partial_{ii}$.
For $p\ge1$, $\epsilon>0$ and a smooth positive cutoff $\rho$, consider
an interior maximum of $\rho^p\lambda_1\exp(\epsilon|Dw|^2)$.
There is a smooth local unit vector field $e$, with $e=e_1$ at that
point, such that $\Lambda=e^\top We$ and $q_i=w_{11i}/\lambda_1$ satisfy
\begin{equation}\label{eq:maxest}
 \mathcal L\log\Lambda\ge
 \sum_{\substack{i>1\\W_{ii}<\lambda_1}}
 \left(\frac{2\lambda_1}{\lambda_1-W_{ii}}-1\right)a_iq_i^2-a_1q_1^2 .
\end{equation}
If $2|D\rho|^2,8|Dw|^2\le C$ and $\mathcal L\log\rho\ge-C/\rho^2$
at the maximum, then
\[
 0\ge(2\epsilon-C\epsilon^2)\mu^2-C(p^2+p)/\rho^2 .
\]
\end{lemma}
\begin{proof}
We first record the coefficient bounds. For $i\le d$, let $A,B,C_0$ be the
elementary symmetric functions $\sigma_{l-1},\sigma_l,\sigma_{l-2}$ of $\lambda|i$, respectively. By
\eqref{eq:spectrum} and Newton's inequalities,
\begin{equation}
 \mu=\frac{\lambda_i A+B}{\lambda_i C_0+A},\qquad
 \frac{1}{l(1+\lambda_i/\mu)^2}\le a_i
 =\frac{A^2-BC_0}{(\lambda_i C_0+A)^2}\le\min(1,\mu^2/\lambda_i^2). \label{eq:coeff}
\end{equation}
Here $f_n=\lambda_i C_0+A$ and $f_i=A-\mu C_0$. Substituting the expression for $\mu$ and using
$BC_0/A^2\le(l-1)/l$, $\mu C_0\le A$ and $\lambda_i A\le\mu(\lambda_i C_0+A)$ gives the two bounds.
For $l=1$ we have $a_i=1$ and $\mu=\sum_{i=1}^d\lambda_i\ge\lambda_1$.
In all cases $\mu\le d\lambda_1$.

For any smooth unit field $e$ with $e=e_1$ at the maximum,
$\rho^p\Lambda\exp(\epsilon|Dw|^2)$ has a local maximum at the same
point. Since $\Lambda_i=w_{11i}$ there, the first derivative condition
and the differentiated equation yield
\[
 q_i=-p\rho_i/\rho-2\epsilon W_{ii}w_i,\qquad
 \mathcal L|Dw|^2=2\sum a_iW_{ii}^2\ge2\mu^2.
\]
To prove \eqref{eq:maxest}, set $H=D^2w_1$ in the eigenframe at the maximum. Differentiating the
equation once and twice yields
\[
 D\sigma_l(W):H=0,\qquad
 f_n\mathcal Lw_{11}=-D^2\sigma_l(W)[H,H].
\]
Since $\mathcal F_l$ is concave and has the same smooth zero hypersurface as $\sigma_l$ near this
point, $D^2\sigma_l$ is nonpositive on the tangent hyperplane to that hypersurface. More explicitly,
differentiate both equations twice along a curve on the hypersurface with tangent vector $H$ and
eliminate its acceleration using \eqref{eq:spectrum}. This yields
$D^2\sigma_l[H,H]=(\tr T_{l-1}) D^2\mathcal F_l[H,H]$.
Expanding the principal minors yields
\[
 D^2\sigma_l(W)[H,H]=
 \sum_{a\ne b}\sigma_{l-2}(W|ab)(H_{aa}H_{bb}-H_{ab}^2).
\]
The diagonal part and each symmetric pair of off-diagonal entries are separately tangent to the
hypersurface, and there are no cross terms between these groups. Retain the off-diagonal pairs
$(1,i)$ and write $\Delta_i=\lambda_1-W_{ii}$. The identity
$f_i-f_1=\Delta_i\sigma_{l-2}(W|1i)$ implies
\[
 \mathcal Lw_{11}\ge\sum_{\Delta_i>0}
 \frac{2(a_i-a_1)}{\Delta_i}w_{11i}^2.
\]
Near the maximum point $\xi$, normalize $e_1+(x_1-\xi_1)\sum_{\Delta_i>0}b_i e_i$ to obtain $e(x)$,
where $b_i=w_{11i}(\xi)/\Delta_i$ are constants. Variation of the vector field contributes the
additional term
\[
 \mathcal L\Lambda-\mathcal Lw_{11}
 =a_1\sum_{\Delta_i>0}(4b_iw_{11i}-2b_i^2\Delta_i)
 =2a_1\sum_{\Delta_i>0} w_{11i}^2/\Delta_i .
\]
If $\lambda_1$ has multiplicity greater than one, let $E_1$ denote its eigenspace. For each constant
unit vector $e\in E_1$, the function $\rho^p(e^\top We)\exp(\epsilon|Dw|^2)$ also has a local maximum
there. The first-order condition gives
\[
 D^3w[e,e,e_i]=\lambda_1(-p\rho_i/\rho-2\epsilon W_{ii}w_i)=\lambda_1q_i .
\]
By polarization, $w_{abi}=\lambda_1q_i\delta_{ab}$ for the first two indices in $E_1$. If
$e_i\in E_1$, choose $e_a\perp e_i$ in the same eigenspace. Then $\lambda_1q_i=w_{aai}=w_{iaa}=0$.
Thus terms with $\Delta_i=0$ may be omitted.
Combining the two contributions yields $\mathcal L\Lambda\ge\sum_{\Delta_i>0}2a_iw_{11i}^2/\Delta_i$.
Dividing by $\lambda_1$ and subtracting $\sum_i a_iq_i^2$ proves \eqref{eq:maxest}. Since
$\Lambda\le\lambda_{\max}(W)$ with equality at the maximum, the maximum principle gives
\begin{equation}\label{eq:test}
 0\ge\mathcal L\log\Lambda+p\mathcal L\log\rho
                   +2\epsilon\sum_i a_iW_{ii}^2 .
\end{equation}

The following estimates apply to both cutoffs. By \eqref{eq:coeff} we have $a_iW_{ii}^2\le\mu^2$.
Since each coefficient in parentheses in \eqref{eq:maxest} is at least $-1$,
\[
 \mathcal L\log\Lambda\ge-\sum_i a_i q_i^2
 \ge-\frac{2p^2|D\rho|^2}{\rho^2}-8\epsilon^2\mu^2|Dw|^2.
\]
By the hypotheses on $C$, substitution into \eqref{eq:test} yields the
claimed bound.
\end{proof}

In particular, fix $0<\epsilon<1/C$ and $\delta>0$. At a maximum with
$\mu\ge\delta\lambda_1$ we have
\begin{equation}\label{eq:compare}
 \rho\lambda_1\le\delta^{-1}
 \sqrt{\frac{C(p^2+p)}{2\epsilon-C\epsilon^2}} .
\end{equation}
This also bounds the maximum of the test function when $\rho$ is
bounded above and $p$ is fixed.

\subsection{Hessian bounds between positive levels}\label{sec:between}
\begin{lemma}\label{lem:upper}
On each compact subset of $\R^n\setminus K$, $D^2v_m$ is uniformly
bounded for all sufficiently large $m$ and $v_m\to u$ in $C^1$.
Consequently $u\in C^{1,1}_{\rm loc}(\R^n\setminus K)$ and $|Du|>0$.
\end{lemma}
\begin{proof}
Fix $a\in I_k$ and use Corollary~\ref{cor:far} to choose
$b\in(a,t_\infty)$ above any prescribed level in $I_k$. On $a<v_m<b$
apply Lemma~\ref{lem:maximum} with $w=v_m$, $l=k$ and
$\rho=v_m-a$. The estimate \eqref{eq:farbounds} controls the Hessian on
the upper level, and the cutoff vanishes on the lower level. Put
$Q'=\sum_{i>1}a_i w_i^2$. Since
$\mathcal Lw=0$,
\[
 \mathcal L\log\rho=-(Q'+a_1w_1^2)/\rho^2 .
\]
By \eqref{eq:slopes}, we may fix $C\ge 1+10\sup |Dw|^2$ uniformly
in $m$ on these bands. Since $D\rho=Dw$, this choice also satisfies
the cutoff bounds in Lemma~\ref{lem:maximum}. Take $\delta=1/32$.
When $\mu\ge\delta\lambda_1$, \eqref{eq:compare} suffices for
$0<\epsilon<1/C$. Suppose now that $\mu<\delta\lambda_1$. For the smooth
approximations, the tangential block is positive definite and the full Hessian has negative
determinant. The cofactor identity therefore implies $Dw^\top W^{-1}Dw<0$, whence
\[
 \sum_{i\le d}w_i^2/\lambda_i<w_n^2/\mu,\qquad
 a_1w_1^2\le(\mu/\lambda_1)w_n^2\le\delta Q'.
\]
In \eqref{eq:maxest} the coefficients in parentheses for the contributing positive eigendirections
are at least $1$. The coefficient in the negative direction is $(\lambda_1-\mu)/(\lambda_1+\mu)>1/2$.
For a multiple top eigenvalue the corresponding $q_i=0$. Using $(a'+b')^2\ge (a')^2/2-(b')^2$ and
bounding $a_1q_1^2$ from above, we find
\[
 0\ge\frac{(p^2/4-p)Q'-(2p^2+p)a_1w_1^2}{\rho^2}
       +(2\epsilon-C\epsilon^2)\mu^2 .
\]
Take $p=16$. Since $Dw^\top W^{-1}Dw<0$, we have $w_n\ne0$ and hence $Q'>0$. The numerator of the
first term is at least $(48-528/32)Q'=63Q'/2>0$. With the same choice
$0<\epsilon<1/C$ the second term is nonnegative, a contradiction.
Thus the maximum occurs either at level $b$ or at an interior
point where the two extreme eigenvalues are comparable in magnitude. In either case the bound is
independent of $m$.
Given a compact subset of the exterior, decrease $a$ and use Corollary~\ref{cor:far} to increase $b$
so that the compact set and a fixed neighborhood lie in a smaller band of positive levels. There
$\rho$ is bounded away from zero. Together with $\mu\le d\lambda_1$ this yields a uniform bound on
$\|D^2v_m\|$. By local compactness and uniqueness of the uniform limit, $v_m\to u$ in $C^1$ on
compact subsets, $u\in C^{1,1}_{\rm loc}$ and, by \eqref{eq:slopes}, $|Du|>0$.
\end{proof}
\subsection{Separation from the boundary in gradient space}\label{sec:separate}

Fix $x_0\notin K$, $t_0=u(x_0)\in I_k$ and
$y_0=Du(x_0)=r_0\nu_0$. Here $r_0=|Du(x_0)|>0$ and $\nu_0=y_0/r_0$.
Apply Corollary~\ref{cor:far} with $t_*=t_0$ and $\eta=r_0/4$.
Fix the resulting level $b$. By Lemma~\ref{lem:upper},
\[
 t_m=v_m(x_0)\to t_0,\qquad y_m=Dv_m(x_0)\to y_0 .
\]
In particular $0<t_m<b<H_m$ for all sufficiently large $m$.

We estimate the inverse Hessian in gradient space. In quasilinear problems on convex rings, Liu and
Shi~\cite{liu} studied the gradient map by following the gradient magnitude along a fixed normal.
Here the required monotonicity follows from \eqref{eq:support}.

In each smooth approximating ring, fix $\nu$ and write the support point at level $t$ as
$\mathsf x_m(\nu,t)=h_m\nu+\nabla h_m$. Since $Dv_m(\mathsf x_m)=r\nu$ and $r=1/h_{m,t}$ is strictly
decreasing, $Dv_m$ is injective on $\{0<v_m<b\}$ and has image
\[
 \mathcal D_m=\{r\nu:\ell_m(\nu)<r<g_m(\nu)\},\quad
 \ell_m(\nu)=h_{m,t}(\nu,b)^{-1},\quad
 g_m(\nu)=h_{m,t}(\nu,0)^{-1}.
\]
By \eqref{eq:spectrum} the matrix $D^2v_m$ is invertible at every point. Thus the gradient map is a
diffeomorphism onto its image. Define
\[
 w_m(r\nu)=\min_{0\le t\le b}\{r h_m(\nu,t)-t\}.
\]
In $\mathcal D_m$ the minimizing level $t=t(r,\nu)$ is uniquely determined by $r h_{m,t}=1$.
Differentiating in $r$ and in the angular variables eliminates the terms containing $Dt$, giving
\[
 Dw_m=h_m\nu+\nabla h_m=\mathsf x_m(\nu,t),\qquad
 W=D^2w_m(y)=(D^2v_m(Dw_m(y)))^{-1}.
\]
The complementary identity $\sigma_j(W)=\det(W)\sigma_k(W^{-1})$ yields $\sigma_j(W)=0$. Inversion
preserves the signature, so by Lemma~\ref{lem:spec}, $\mathcal F_j(W)=0$ and $\Delta w_m\ge0$.
Differentiating the stationarity condition yields $t_r=-h_{m,t}/(r h_{m,tt})$. Since $(w_m)_r=h_m$,
we have
\begin{equation}
 (w_m)_{rr}=-\frac{h_{m,t}^2}{r h_{m,tt}}<0,\qquad y^\top W y<0 . \label{eq:dual}
\end{equation}
\begin{lemma}\label{lem:sep}
Let $x_0\notin K$, $y_0=Du(x_0)$ and $\nu_0=y_0/|y_0|$. Suppose that
$F_K(\nu_0)=\{p_0\}$. With the level $b$ chosen above and
$\mathcal D_m=Dv_m(\{0<v_m<b\})$, there is a constant $d_*>0$ such
that $B(y_0,d_*)\subset\mathcal D_m$ for all sufficiently large $m$.
\end{lemma}
\begin{proof}
Since $y_m\in\mathcal D_m$, $y_m\to y_0$ and $\sup\ell_m<r_0/4$,
it suffices to exclude a subsequence with
$\xi_m=g_m(\nu_m)\nu_m$ and $|\xi_m-y_m|\to0$. Suppose there is such
a subsequence and relabel it.
For $r\ge g_m(\nu)$ the objective has nonnegative derivative at $t=0$, so $w_m(y)=h_{P_m}(y)$. As we
approach the interface from within $\mathcal D_m$, the only limiting solution of the stationarity
equation is $t=0$. Since $h_{m,tt}(\nu,0)>0$, the stationary branch extends smoothly up to the
interface from within, and $Dw_m$ tends to $\mathsf x_m(\nu,0)=Dh_{P_m}(g_m(\nu)\nu)$. As
$\sup\ell_m<r_0/4$, we may integrate by parts on both sides for any nonnegative
$\psi\in C_c^\infty(\{|y|>r_0/4\})$. The matching values and normal derivatives cancel the interface
contributions and give
\[
 \int w_m\Delta\psi
 =\int_{\mathcal D_m}\psi\Delta w_m+
   \int_{\{r>g_m(\nu)\}}\psi\Delta h_{P_m}\ge0 .
\]
The second term is nonnegative by convexity of the support function. All sublevel sets under
consideration lie in the uniformly bounded sets $P_m(b)$. Thus the functions
$y\mapsto h_{P_m(t)}(y)-t$ have a common Lipschitz constant, which passes to the infimum $w_m$. Since
$w_m(0)=-b$, we can take a locally uniformly convergent subsequence. Its limit is distributionally
subharmonic on the indicated open set.

Now $\xi_m\to y_0$ and $w_m(\xi_m)=h_{P_m}(\xi_m)$. Testing with $t=0$
shows that $w_m\le h_{P_m}$. Since $h_{P_m}$ converges locally uniformly to
$h_K$, the limit $w$ satisfies $w\le h_K$ with $w(y_0)=h_K(y_0)$.

Fix $0<a_0<t_0$. For all sufficiently large $m$ the minimizing level at $y_m$ is $t_m$ with
$t_m\ge a_0$. Testing at $(1-\tau)y_m$ with this level yields
\[
 w_m((1-\tau)y_m)\le(1-\tau)w_m(y_m)-\tau t_m.
\]
First fix $0<\tau<1/2$ and let $m\to\infty$ to obtain
$w((1-\tau)y_0)\le(1-\tau)h_K(y_0)-\tau a_0$. As $\tau\downarrow0$ consider the difference quotients
\[
 \mathcal V_\tau(z)=\frac{w(y_0+\tau z)-w(y_0)}{\tau}.
\]
By the Lipschitz bound a subsequence converges locally uniformly to a function $\mathcal V$. Since
$w$ is subharmonic on a fixed neighborhood of $y_0$, the limit $\mathcal V$ is subharmonic on all of
$\R^n$. Uniqueness of the support point implies $Dh_K(y_0)=p_0$. From $w\le h_K$, contact at the base
point and the one-sided inequality above we obtain
\[
 \mathcal V(z)\le p_0\cdot z,\quad \mathcal V(0)=0,\quad
 \mathcal V(-y_0)\le-p_0\cdot y_0-a_0.
\]
The subharmonic function $\mathcal V(z)-p_0\cdot z$ attains its maximum at the origin. The strong
maximum principle yields $\mathcal V(z)=p_0\cdot z$, contradicting
the last inequality. Thus $y_m$ stays a positive distance from both
interfaces. Since $y_m\to y_0$, decreasing the distance bound by a
factor of two produces the desired ball.
\end{proof}

\subsection{A one-sided cutoff for the inverse Hessian}\label{sec:trunc}
\begin{lemma}\label{lem:inverse}
If $F_K(\nu_0)=\{p_0\}$ as in Lemma~\ref{lem:sep}, there
exist a neighborhood $U$ of $x_0$ and constants $C_U,m_U$ such that
$\sup_U\|(D^2v_m)^{-1}\|\le C_U$ for every $m\ge m_U$. Moreover,
$u$ is smooth on a possibly smaller $U$ and $D^2u$ is invertible there.
\end{lemma}
\begin{proof}
Fix $0<\delta_0<\min\{d_*/8,r_0/8\}$. By Lemma~\ref{lem:sep},
$B(y_0,4\delta_0)\subset\mathcal D_m$. Choose a spherical neighborhood of $\nu_0$, denoted by
$\mathcal N$, so that $(r_0+2\delta_0)\nu$ lies in this ball for every direction in the neighborhood.
Thus on $\mathcal N$ we have $g_m>r_0+2\delta_0$. By \eqref{eq:farbounds}, $0<c_b\le\ell_m(\nu)<r_0/4$.
Take a smooth function $0\le\chi\le1$ on the sphere with $\operatorname{supp}\chi\Subset\mathcal N$
such that $\chi$ equals $1$ near $\nu_0$. Set
\[
 g(\nu)=c_b/2+(r_0+\delta_0-c_b/2)\chi(\nu),\qquad
 \rho(r\nu)=g(\nu)-r,\qquad
 \mathcal O_m=\mathcal D_m\cap\{\rho>0\}.
\]
Then $\rho(y_0)=\delta_0$. If
$r\nu\in\overline{\mathcal O_m}$, then
\[
 c_b\le\ell_m(\nu)\le r\le g(\nu)\le r_0+\delta_0 .
\]
Hence $\chi(\nu)>0$, $\nu\in\mathcal N$ and $g_m(\nu)-r>\delta_0$. Thus $\overline{\mathcal O_m}$ is
compact, and the boundary lies in the union of $\rho=0$ and $r=\ell_m(\nu)$. Since $r\ge c_b$ and $g$
is fixed, the cutoff $\rho$ has a $C^2$ bound independent of $m$, and
\[
 y\cdot D\rho=-|y|.
\]

To bound the test function on the part of the boundary where $\rho>0$,
we need the one-sided trace of the full Hessian $D^2w_m$ on the inner interface
$\Sigma_m^b=\{\ell_m(\nu)\nu:\nu\in\Sph\}$. We first establish this
trace from within $\mathcal D_m$ for each fixed $m$, then bound it
uniformly in $m$.

Fix any $y_*=\ell_m(\nu_*)\nu_*$ and set $x_*=\mathsf x_m(\nu_*,b)$. Since $0<b<H_m$, the point $x_*$
lies in the interior of the original ring. Positive curvature from Proposition~\ref{prop:ring} and
the spectral description in Lemma~\ref{lem:spec} imply that $D^2v_m(x_*)$ is invertible. Thus $Dv_m$
near $x_*$ has a smooth local inverse $\Xi_m$ defined on an open neighborhood of $y_*$ with
$\Xi_m(y_*)=x_*$.

Consider an arbitrary sequence $y=r\nu\in\mathcal D_m$ tending to
$y_*$. Then $r\to\ell_m(\nu_*)$ and $\nu\to\nu_*$. By compactness of
$[0,b]$ and continuity of the stationarity equation, each accumulation
point $t'$ of the minimizing levels $t(y)$ satisfies
\[
 \ell_m(\nu_*)h_{m,t}(\nu_*,t')=1.
\]
Since $h_{m,tt}>0$, we have $t'=b$. Hence $t(y)\to b$ and $Dw_m(y)=\mathsf x_m(\nu,t(y))\to x_*$.
Choose open neighborhoods of $x_*$ and $y_*$, denoted by $V_x,V_y$, such that $Dv_m:V_x\to V_y$ is a
diffeomorphism. By the convergence just proved, there is a neighborhood of $y_*$, say
$V_y^\prime\subset V_y$, with $Dw_m(\mathcal D_m\cap V_y^\prime)\subset V_x$. On the open set
$\mathcal D_m\cap V_y^\prime$ the identity $Dv_m(Dw_m(y))=y$ and
uniqueness of the local inverse imply $Dw_m(y)=\Xi_m(y)$. Differentiating
on this open set, we obtain
\[
 D^2v_m(Dw_m(y))\,D^2w_m(y)=I,\qquad
 D^2w_m(y)=\big[D^2v_m(Dw_m(y))\big]^{-1}=D\Xi_m(y).
\]
Since $D\Xi_m$ is continuous at $y_*$, we may now let $y$ tend to $y_*$
from within $\mathcal D_m$ along any sequence. It follows that
\begin{equation}\label{eq:innertrace}
 \lim_{\substack{y\to y_*\\ y\in\mathcal D_m}}D^2w_m(y)
 =D\Xi_m(y_*)=\big[D^2v_m(\mathsf x_m(\nu_*,b))\big]^{-1}.
\end{equation}
The right-hand side depends continuously on $\nu_*$ and is independent
of the inverse chart. Thus the traces agree on overlaps, and
\eqref{eq:farbounds} bounds their norms by $C_b$ uniformly in the normal
direction and in all sufficiently large $m$.

We can now apply the maximum principle on the truncated domain.
Let $W_m,Y_m$ be the continuous extensions to $\overline{\mathcal O_m}$
of $D^2w_m,Dw_m$ from within $\mathcal D_m$, respectively.
For $p\ge1$ and $\epsilon>0$ define
\[
 \mathcal T_m(y)=\rho(y)^p\,\lambda_{\max}(W_m(y))
                 \exp\big(\epsilon|Y_m(y)|^2\big).
\]
By continuity of the largest eigenvalue, $\mathcal T_m$ attains its maximum on the compact set
$\overline{\mathcal O_m}$. It vanishes on $\rho=0$, including the intersection of the two boundary
pieces. On $\Sigma_m^b\cap\{\rho>0\}$, equations \eqref{eq:innertrace} and \eqref{eq:farbounds} provide
a uniform upper bound.

It remains to bound $\mathcal T_m$ at an interior maximum.
We apply the estimates of Section~\ref{sec:max} with $w=w_m$ and
$l=j$. Let $R_\rho,D_\rho,H_\rho$ be uniform upper bounds for $\rho$, $|D\rho|$ and $\|D^2\rho\|$ on the closed truncated
domains. We also have $|Y_m|\le G_0$ for a constant $G_0$ independent of $m$.
Indeed, $Y_m(y)\in P_m(b)$ for
every $y\in\overline{\mathcal O_m}$ and these sublevel sets are uniformly
bounded. Using $0<a_i\le1$, we obtain
\[
 \mathcal L\log\rho
 =\frac{\sum_i a_i\rho_{ii}}{\rho}-\frac{\sum_i a_i\rho_i^2}{\rho^2}
 \ge-\frac{nR_\rho H_\rho+D_\rho^2}{\rho^2}.
\]
Fix
\[
 C=\max\{1,\,2D_\rho^2,\,nR_\rho H_\rho+D_\rho^2,\,10G_0^2\}.
\]
This choice of $C$ is independent of $m,\delta,\epsilon,p$ and
meets the hypotheses of Lemma~\ref{lem:maximum}. If $\mu\ge\delta\lambda_1$ at an interior
maximum, \eqref{eq:compare} bounds $\rho\lambda_1$ for $0<\epsilon<1/C$.

When $j=1$ we have $\mu\ge\lambda_1$, so this already suffices for
$\delta\le1$. To treat the remaining case, keep $b,\delta_0,g,\rho,C$
fixed and choose $M>\max\{1,4D_\rho^2\}$ and $0<\delta<\min\{1/M,1/3\}$.
Suppose $\mu<\delta\lambda_1$ and set
$S=\{n\}\cup\{i\le d:\lambda_i\le M\mu\}$. Then $1\notin S$.
By \eqref{eq:dual},
\[
 \sum_{i\notin S} y_i^2
 \le \frac1{M\mu}\sum_{i\notin S}\lambda_i y_i^2
 \le \frac{y_n^2}{M}\le\frac{|y|^2}{M} .
\]
The contribution of these indices to $y\cdot D\rho=-|y|$ has magnitude
at most $|y|D_\rho/\sqrt M<|y|/2$. Applying Cauchy--Schwarz and the lower
bound in \eqref{eq:coeff} on $S$, we conclude that
\[
 \left|\sum_{i\in S}y_i\rho_i\right|\ge |y|/2,\qquad
 \sum_{i\in S}a_i\rho_i^2\ge[4j(1+M)^2]^{-1}.
\]

In \eqref{eq:maxest} the coefficients in parentheses for positive eigendirections in $S$ are at least
$1$, and the coefficient in the negative direction is $(\lambda_1-\mu)/(\lambda_1+\mu)>1/2$. Drop the
nonnegative terms outside $S$ and retain $-a_1q_1^2$. Substituting
$q_i=-p\rho_i/\rho-2\epsilon W_{ii}w_i$ and using $(a+b)^2\ge a^2/2-b^2$, $a_iW_{ii}^2\le\mu^2$ and
$a_1\le\delta^2$ yields
\begin{align*}
 \tfrac12\sum_{i\in S}a_iq_i^2
 &\ge\frac{p^2}{4\rho^2}\sum_{i\in S}a_i\rho_i^2
      -2\epsilon^2\mu^2|Dw|^2,\\
 a_1q_1^2
 &\le 2\delta^2 p^2|D\rho|^2/\rho^2+8\epsilon^2\mu^2|Dw|^2 .
\end{align*}
Substituting in \eqref{eq:test} and using $2D_\rho^2\le C$ and $10G_0^2\le C$ yields
\[
 0\ge\left(\frac1{16j(1+M)^2}-C\delta^2\right)\frac{p^2}{\rho^2}
         -\frac{Cp}{\rho^2}+(2\epsilon-C\epsilon^2)\mu^2 .
\]
Put $\gamma_M=[16j(1+M)^2]^{-1}$. Shrinking $\delta$ if necessary,
choose the parameters in the order
\[
 0<\delta<\min\{1/M,1/3\},\quad C\delta^2<\gamma_M/2,\quad
 0<\epsilon<1/C,\quad p>\max\{1,2C/\gamma_M\}.
\]
The right-hand side is now strictly positive. This contradiction rules out
$\mu<\delta\lambda_1$ at an interior maximum of the test function. Combining
the estimate for $\mu\ge\delta\lambda_1$ with the boundary bounds leads to
\[
 \max_{\overline{\mathcal O_m}}\mathcal T_m\le
 e^{\epsilon G_0^2}
 \max\left\{R_\rho^p C_b,\,
 \frac{R_\rho^{p-1}}{\delta}
 \sqrt{\frac{C(p^2+p)}{2\epsilon-C\epsilon^2}}\right\}=:C_* .
\]

We transfer this bound back to the original coordinates.
By continuity of $Du$ and $\rho$, choose a neighborhood $U\Subset\R^n\setminus K$
of $x_0$ such that $0<u<b$ on $\overline U$ and $Du(\overline U)$
lies in a neighborhood of $y_0$ compactly contained in
$B(y_0,d_*)\cap\{\rho>\delta_0/2\}$. Lemmas~\ref{lem:upper} and~\ref{lem:sep}
then imply $Dv_m(U)\subset\mathcal O_m$ and
$\rho(Dv_m(x))\ge\delta_0/2$ on $U$ for all large $m$. As $\mu\le d\lambda_1$,
\[
 \sup_U\|(D^2v_m)^{-1}\|\le d C_*(2/\delta_0)^p .
\]
Combining with Lemma~\ref{lem:upper}, we obtain for $m\ge m_U$
\begin{equation}\label{eq:local-inverse}
 \sup_U\big(\|D^2v_m\|+\|(D^2v_m)^{-1}\|\big)\le C_U.
\end{equation}

We now use \eqref{eq:local-inverse} to recover uniform ellipticity. Set
\[
 \mathcal A_U=\overline{\bigcup_{m\ge m_U}\{D^2v_m(x):x\in U\}} .
\]
The set $\mathcal A_U$ is compact and lies at a positive distance
from the singular matrices. Each of its elements has one negative
and $d$ positive eigenvalues. Lemma~\ref{lem:spec} and
compactness allow us to choose $\delta>0$ so that $\mathcal F_k$ is smooth on the closed
$\delta$-neighborhood of $\mathcal A_U$ and $\lambda I\le D\mathcal F_k\le\Lambda I$ there. Using
this closed neighborhood in \eqref{eq:extop} as $\mathcal A$ yields a concave uniformly elliptic
operator $\widehat F_U$. By Lemma~\ref{lem:extension} it agrees there with
$\mathcal F_k$, so $\widehat F_U(D^2v_m)=0$.

On each ball $B_{2s}(x_0)\Subset U$, rescale $-v_m$ to the unit ball
and apply the Evans--Krylov interior
estimate~\cite[Theorem 1]{ek} to the convex uniformly elliptic operator $N\mapsto-\widehat F_U(-N)$.
We obtain
\[
 \|v_m\|_{C^{2,\gamma}(B_s(x_0))}
 \le C(s,n,\lambda,\Lambda)\|v_m\|_{C^{1,1}(B_{2s}(x_0))}.
\]
The right-hand side is uniformly bounded by \eqref{eq:slopes} and \eqref{eq:local-inverse}.
Compactness and uniqueness of the $C^1$ limit imply $v_m\to u$ locally in $C^2$. Thus
$D^2u(x)\in\mathcal A_U$ and, for every $\xi\in\R^n$,
\[
 |D^2u(x)\xi|=\lim_{m\to\infty}|D^2v_m(x)\xi|\ge C_U^{-1}|\xi| .
\]
Hence $D^2u$ is invertible. The uniform $C^{2,\gamma}$ estimate passes
to $u$ on smaller balls.

To obtain smoothness, we apply Schauder estimates to difference
quotients. For a unit vector $e$ and
sufficiently small $|h|>0$, the entire segment joining $D^2u(x)$ and
$D^2u(x+he)$ lies in the $\delta$-neighborhood of $\mathcal A_U$.
The difference quotient $(u(x+he)-u(x))/h$ solves a linear equation
whose coefficient matrix is the average of $D\mathcal F_k$ along
this segment. These matrices are uniformly elliptic and uniformly
$C^\gamma$ in $x$, independently of $h$. Interior Schauder estimates
and passage to the limit give $\partial_e u\in C^{2,\gamma}$ locally.
Iterating on the smooth branch of $\mathcal F_k$ gives $u\in C^\infty$ locally.
The inverse function theorem now applies to $Du$.
\end{proof}

\subsection{Positivity of the tangential Hessian}\label{sec:positive}
\begin{proof}[Proof of Proposition~\ref{prop:local}]
The first assertion follows from Lemma~\ref{lem:upper}. Fix $\nu$ with
$F_K(\nu)$ a singleton and $t\in I_k$. Choose an extreme point $x_0$
of $F_{K(t)}(\nu)$. The level hypersurface is $C^1$ with nonvanishing
gradient, so $Du(x_0)$ is a positive multiple of $\nu$.
By Lemma~\ref{lem:inverse}, $u$ is smooth and $D^2u$ is invertible near
$x_0$. Write $p=Du$ and let $A$ be the tangential Hessian block.
Convexity of the sublevel sets implies $A\ge0$. Since $\det D^2u<0$,
the cofactor identity yields
\[
 Z=-p^\top(D^2u)^{-1}p=-\frac{|p|^2\det A}{\det D^2u}\ge0.
\]
Near $x_0$ take the smooth local inverse of $y=Du(x)$, denoted by
$x=x(y)$. Define $w(y)=x(y)\cdot y-u(x(y))$. Then
\[
 Dw=x(y),\quad D^2w=(D^2u)^{-1},\quad
 \mathcal F_j(D^2w)=0,\quad Z(x(y))=-r^2w_{rr}(y),\quad r=|y|.
\]
Since $\sigma_j(D^2w)=\det(D^2w)\sigma_k(D^2u)=0$ and inversion preserves the signature,
Lemma~\ref{lem:spec} yields smoothness and strict ellipticity of $\mathcal F_j$ near the Hessian under
consideration. Shrinking to a connected neighborhood compactly contained in the domain of the local
inverse ensures uniform ellipticity.

For small $s$ let $w_s(y)=w((1+s)y)$. Its Hessian is $(1+s)^2D^2w((1+s)y)$, so $w_s$ satisfies the
same equation. At $s=0$ we have $\partial_s w_s=y\cdot Dw$ and $\partial_s^2w_s=y^\top D^2w\,y$.
Differentiating the equation twice and using concavity yields
\[
 D\mathcal F_j(D^2w):D^2(y^\top D^2w\,y)
 =-D^2\mathcal F_j(D^2w)[D^2(y\cdot Dw),D^2(y\cdot Dw)]\ge0 .
\]
Put $T(y)=y^\top D^2w(y)y=-Z(x(y))\le0$. If $Z(x_0)=0$, then $T$ attains its maximum $0$ at an
interior point. By the preceding inequality and local uniform ellipticity, the strong maximum
principle yields $T\equiv0$ on a connected neighborhood. Since $r>0$, we have $w_{rr}=0$. On a product
neighborhood in polar coordinates we may therefore write $w(r,\xi)=r a(\xi)+b(\xi)$. Fixing $\xi=\nu$
yields
\[
 x(r)=Dw(r\nu)=a(\nu)\nu+\nabla a(\nu)+\frac{\nabla b(\nu)}r,
 \qquad u(x(r))=-b(\nu)=t .
\]
Since $x'(r)=D^2w(r\nu)\nu\ne0$, we must have $\nabla b(\nu)\ne0$. With $1/r$ as parameter, $x(r)$
describes a straight line on both sides of $x_0$. All these points have outer normal $\nu$. By
convexity they lie in the same supporting face and form a nontrivial segment with $x_0$ in its
relative interior, a contradiction to extremality. Thus $A>0$. If the face contained a second point,
the segment joining it to $x_0$ would force a vanishing normal curvature in a tangent direction.
Hence the face consists of $x_0$ alone.

Consider the map $\Psi(x)=(Du/|Du|,u)$. If $D\Psi(x_0)v=0$, the last component implies
$v\perp Du(x_0)$, and the remaining components yield $Av/|Du(x_0)|=0$. Positive definiteness of the
tangential block forces $v=0$. Thus $\Psi$ has a smooth local inverse.
To see that it parametrizes the support points, suppose that some
$x_a\in F_{K(t_a)}(\nu_a)$ lie outside the coordinate neighborhood
with $(\nu_a,t_a)\to(\nu,t)$. Local boundedness and Hausdorff continuity
of the sublevel sets imply that a subsequence converges to a point of
$F_{K(t)}(\nu)=\{x_0\}$, a contradiction. The principal curvatures remain
positive and the gradient remains nonzero near $x_0$, so $X_h>0$,
$h_\tau>0$ and \eqref{eq:support} hold there.
\end{proof}

\begin{proof}[Proof of Theorem~\ref{th:strict}]
Fix $x\in\R^n\setminus K$ and put $t=u(x)\in I_k$, where $u=u_K$.
By Proposition~\ref{prop:ext}, $x\in\partial K(t)$.
Proposition~\ref{prop:local} ensures that $u\in C^{1,1}_{\rm loc}$ in
the exterior and $Du(x)\ne0$. Thus~$\nu=Du(x)/|Du(x)|$ is the outer unit
normal to $K(t)$ at $x$, so $x\in F_{K(t)}(\nu)$. Two distinct points
of $F_K(\nu)$ would span a segment in $\partial K$, contrary to strict
convexity. Applying Proposition~\ref{prop:local} in this direction, we
obtain $F_{K(t)}(\nu)=\{x\}$ and positive principal curvatures at $x$.

To obtain smoothness in the ambient variables, write
$h(\xi,\tau)=h_{K(\tau)}(\xi)$. By the same proposition, $h$ is smooth
near $(\nu,t)$, with $X_h>0$ and $h_\tau>0$. If $y\in F_{K(\tau)}(\xi)$,
then $\eta\mapsto h(\eta,\tau)-y\cdot\eta$ has a minimum of zero at
$\xi$. Its first derivative on the sphere vanishes there, so
$y-(y\cdot\xi)\xi=\nabla h(\xi,\tau)$. Hence the support point is
$p(\xi,\tau)=h\xi+\nabla h$, with $p(\nu,t)=x$ and $u(p(\xi,\tau))=\tau$.
For $\zeta\in\xi^\perp$, the normal part of $D_\zeta\nabla h$ cancels
$(\nabla h\cdot\zeta)\xi$ in $D_\zeta(h\xi)$. Thus for $s\in\R$,
\[
 Dp(\xi,\tau)[\zeta,s]=X_h\zeta+s(\nabla h_\tau+h_\tau\xi).
\]
If this vector vanishes, its normal component $s h_\tau$ must vanish.
Since $h_\tau>0$, we have $s=0$. Then $X_h\zeta=0$ forces $\zeta=0$.
By the inverse function theorem, $p$ has a smooth local inverse whose
last coordinate is $u$. Since $x$ was arbitrary, $u$ is smooth throughout
the exterior.

The tangential block of $D^2u$ is $|Du|$ times the positive definite
second fundamental form of the level hypersurface. Interlacing yields
at least $n-1$ positive eigenvalues. Since $k\le n-1$, a nonnegative
remaining eigenvalue would force $\sigma_k(D^2u)>0$, contrary to
\eqref{eq:ext}. Thus Lemma~\ref{lem:spec} implies $D\mathcal F_k(D^2u)>0$.
The ellipticity is uniform on compact subsets by continuity.
\end{proof}

\section{Rigidity from contact at one level near infinity}\label{sec:eq}

\begin{proposition}\label{prop:contact}
Let $1\le k<n$, let $K_0,K_1$ be convex bodies and fix $\theta\in(0,1)$.
For $i=0,1,\theta$, choose $b_{*,i}$ as in Lemma~\ref{lem:far} so that
$u_i=u_{K_i}$ is smooth with nonzero gradient on $\{b_{*,i}<u_i<t_\infty\}$
and all its level hypersurfaces there have positive principal curvatures.
Put $b_*=\max\{b_{*,0},b_{*,1},b_{*,\theta}\}$.
Suppose that for some $t\in(b_*,t_\infty)$ and $\nu\in\Sph$,
\[
 h_{K_\theta(t)}(\nu)=(1-\theta)h_{K_0(t)}(\nu)+\theta h_{K_1(t)}(\nu).
\]
Then there are $c>0$ and $b_0\in\R^n$ such that
\[
 K_1(\tau)=cK_0(\tau)+b_0\qquad (0\le\tau<t_\infty).
\]
If $2k>n$, necessarily $c=1$.
\end{proposition}

\subsection{Propagation of contact}
\begin{proof}[Proof of Proposition~\ref{prop:contact}]
Choose $a_i\in\operatorname{int} K_i$ for $i=0,1$. Translate $K_i$ by
$-a_i$ and $K_\theta$ by $-\av{a_i}$. By uniqueness, the sublevel sets
undergo the same translations. The contact condition, smoothness and
principal curvatures of the levels are unchanged. We retain the notation
for the translated bodies, which now contain a common ball centered at
the origin. Write
\[
 h_i(\nu,t)=h_{K_i(t)}(\nu)\quad(i=0,1,\theta),\qquad
 H=\av{h_i},\qquad w=h_\theta-H .
\]
By \eqref{eq:layer}, $w\ge0$, and the contact condition supplies a zero
of $w$ in $\Sph\times(b_*,t_\infty)$.

For $i=0,1,\theta$ let $\mathcal O_i$ be the open set of points in
$\Sph\times I_k$ near which $h_i$ is smooth and satisfies $X_{h_i}>0$,
$\partial_t h_i>0$ and \eqref{eq:support}. For $b_*<t<t_\infty$, each
of the three level hypersurfaces is smooth with positive principal
curvatures. Each support point is unique, since a segment in the
supporting face would have zero normal curvature at its midpoint.
By the choice of the thresholds, each $u_i$ is smooth with nonvanishing
gradient in a neighborhood of the entire level. Positive curvature makes
the differential of the Gauss map invertible on the tangent space.
Thus $x\mapsto(Du_i/|Du_i|,u_i)$ has a smooth local inverse.
As in Section~\ref{sec:positive}, uniqueness of the support point and
Hausdorff continuity identify the local inverse with the support
parametrization. Consequently,
\[
 \Sph\times(b_*,t_\infty)\subset\mathcal O_0\cap\mathcal O_1\cap\mathcal O_\theta .
\]
Let $\mathcal U$ be the component of this intersection containing the
connected band $\Sph\times(b_*,t_\infty)$.

On $\mathcal U$ put $J_i=J(h_i)$. By linearity of $J$, the support function equation and the tangent
plane inequality for $B$ at $J_\theta$,
\[
 \begin{aligned}
 \LA_{h_\theta} w
 &=B(J_\theta)-\av{B(J_i)}
   -DB(J_\theta)\big[J_\theta-\av{J_i}\big]\\
 &\le B(\av{J_i})-\av{B(J_i)}\le0 .
 \end{aligned}
\]
The common inner ball bounds $h_\theta$ away from zero. Put $\psi=w/h_\theta\ge0$. Since
$\LA_{h_\theta}h_\theta=0$,
\[
 \mathcal P\psi:=h_\theta^{-1}\LA_{h_\theta}(h_\theta\psi)\le0 .
\]
The operator $\mathcal P$ is locally uniformly elliptic and has no
zeroth-order term. The contact point belongs to $\mathcal U$, so the
strong minimum principle makes the zero set of $\psi$ open as well as
closed in $\mathcal U$. Hence $w$ vanishes throughout this component.
Differentiating $h_\theta=H$ twice in $t$ and using \eqref{eq:support},
we obtain
\begin{equation}
 h_\theta=\av{h_i},\qquad B(\av{J(h_i)})=\av{B(J(h_i))}\quad\text{in }\mathcal U . \label{eq:contact}
\end{equation}

\subsection{The dilation factor and the translation}
Fix $(\nu,t)\in\mathcal U$ and choose a common orthonormal frame $e_1,\ldots,e_d$ in $\nu^\perp$.
Write $(X_i,z_i,s_i)=J_i$ and $Q=Q_j$, and set
\[
 P_i^{(0)}=(X_i,z_i),\qquad P_i^{(a)}=(X_i,s_i e_a)\quad(1\le a\le d).
\]
By \eqref{eq:contact}, $P_\theta^{(a)}=\av{P_i^{(a)}}$ for $0\le a\le d$.
Each difference $\Delta_a=\av{Q(P_i^{(a)})}-Q(P_\theta^{(a)})$ is
nonnegative by Lemma~\ref{lem:conv}. From \eqref{eq:sum} and \eqref{eq:contact},
\[
 0=\av{B(J_i)}-B(\av{J_i})=\Delta_0+k^{-1}\sum_{a=1}^d\Delta_a .
\]
Hence equality holds in every summand.

Fix a summand and suppress the superscript $a$. Let $\ell$ be the affine
supporting function of $Q$ at $P_\theta$. Since $Q-\ell\ge0$ and
$\av{Q(P_i)-\ell(P_i)}=0$, positivity of the two weights implies that both
endpoints minimize $Q-\ell$ on the full open set $\Sym_d^+\times\R^d$.
It follows that $DQ(P_0)=D\ell=DQ(P_1)$.

For $1\le a\le d$, vary the vector argument at $s_i e_a$ in any
direction. We obtain
\[
 D_zQ(X_0,s_0e_a)[\eta]=D_zQ(X_1,s_1e_a)[\eta]
 \qquad\text{for all }\eta\in\R^d .
\]
Since $D_zQ(X,z)[\eta]=2\eta^\top L_j(X)z$, we have
$s_0L_j(X_0)e_a=s_1L_j(X_1)e_a$ for every basis vector $e_a$.
Combining this with the vector derivative for $a=0$ yields
\[
 s_0 L_j(X_0)=s_1 L_j(X_1),\qquad L_j(X_0)z_0=L_j(X_1)z_1 .
\]
Set $c=s_1/s_0>0$. Then $L_j(X_1)=c^{-1}L_j(X_0)$ and positive
definiteness implies $z_1=cz_0$. Substitution in
\[
 B(X,z,s)=z^\top L_j(X)z+\frac{s^2}{k}\tr L_j(X)
\]
shows that $B(J_1)=cB(J_0)$, including when $j=1$. Hence
\[
 s_0\nabla c=z_1-cz_0=0,\qquad
 s_0\partial_t c=B(J_1)-cB(J_0)=0 .
\]
Thus $c$ is constant on $\mathcal U$. Put $g=h_1-ch_0$, so $g_t=0$.

For $j\ge2$, the identity $L_j(X_1/c)=L_j(X_0)$ implies $X_1=cX_0$
by Lemma~\ref{lem:inj}. For $j=1$ we have $L_1(X)=I/\tr X$, so we obtain
$\tr X_1=c\tr X_0$. The trace determines the full matrix only for $d=1$,
but taking the trace of $X_1-cX_0=\nabla^2g+gI$ leads to the same
equation in both cases,
\begin{equation}\label{eq:trace-rigid}
 \Delta_{\Sph}g+(n-1)g=0,\qquad g_t=0\quad\text{on }\mathcal U .
\end{equation}
Fix $t_f\in(b_*,t_\infty)$. The entire sphere at $t_f$ lies in $\mathcal U$.
By \eqref{eq:trace-rigid}, the degree-one extension
$P(y)=|y|g(y/|y|,t_f)$ satisfies
\[
 \Delta P(r\nu)=r^{-1}(\Delta_{\Sph}g+(n-1)g)(\nu,t_f)=0\qquad(r>0).
\]
Since $P(y)=O(|y|)$ near zero, the removable singularity theorem yields
a harmonic extension with $P(0)=0$. Homogeneity and differentiability
at zero imply $P(y)=DP(0)\cdot y$. With $\widetilde b=DP(0)$ we have
\begin{equation}\label{eq:similar}
 h_1(\nu,t_f)=c h_0(\nu,t_f)+\widetilde b\cdot\nu
 \qquad(\nu\in\Sph).
\end{equation}

\subsection{Passage to the initial bodies}\label{sec:back}

We extend the homothety to level zero along directions in which
both initial bodies have a unique support point. Let
$\mathcal D=\{\nu\in\Sph:F_{K_0}(\nu),F_{K_1}(\nu)\text{ are singletons}\}$. Each support function is
Lipschitz on $\R^n$ and hence differentiable almost everywhere. At $y\ne0$ its subdifferential is
precisely $F_K(y/|y|)$. The set of nondifferentiability is invariant under positive dilations, so
integration in polar coordinates on an annulus shows that the exceptional directions have spherical
measure zero. Hence $\mathcal D$ has full measure and is dense. The identity for supporting faces of
Minkowski sums,
\[
 F_{K_\theta}(\nu)=(1-\theta)F_{K_0}(\nu)+\theta F_{K_1}(\nu),
\]
shows that the third initial body also has a unique support point in every direction in $\mathcal D$.

The set $\mathcal D$ depends only on the initial bodies. Fix $\nu\in\mathcal D$. Applying
Proposition~\ref{prop:local} to all three bodies for every $t\in I_k$ yields
\[
 \{\nu\}\times I_k\subset\mathcal O_0\cap\mathcal O_1\cap\mathcal O_\theta .
\]
For each $\nu\in\mathcal D$, the set $\{\nu\}\times I_k$ is connected
and meets the same connected band $\Sph\times(b_*,t_\infty)$. It therefore
lies in the component $\mathcal U$ containing that band. This proves
$\mathcal D\times I_k\subset\mathcal U$. Keeping $\nu\in\mathcal D$
fixed, we can integrate $g_t=0$ from $t_f$ to any $t\in I_k$ without
leaving $\mathcal U$. By \eqref{eq:similar},
\[
 h_1(\nu,t)-c h_0(\nu,t)=g(\nu,t_f)=\widetilde b\cdot\nu .
\]
For each $t$, density and continuity extend this identity to all normals.
The same $c,\widetilde b$ work at every level. By Proposition~\ref{prop:ext},
$K_i(t)\to K_i$ in the Hausdorff metric as $t\downarrow0$, so their
support functions converge uniformly. Passing to the limit, we obtain
\[
 h_{K_1}(\nu)=c h_{K_0}(\nu)+\widetilde b\cdot\nu,\qquad \nu\in\Sph .
\]
Restoring the translations, we obtain the asserted identities at all
levels with $b_0=\widetilde b+a_1-ca_0$.

Suppose now that $2k>n$, so $\beta>0$. By Lemma~\ref{lem:limit},
$M=\mathcal R^\beta$ is translation invariant and homogeneous of degree
$\beta$. For any $\tau>0$, the same dilation relates both the initial
bodies and their sublevel sets at $\tau$. Applying \eqref{eq:levels}
twice, we find
\[
 \tau=M(K_1(\tau))-M(K_1)
     =c^\beta\big(M(K_0(\tau))-M(K_0)\big)=c^\beta\tau .
\]
Thus $c=1$. This restriction comes from contact at equal levels.
A general dilation of the initial body rescales the level parameter as
shown in Section~\ref{sec:levels}.
\end{proof}

\subsection{Equality for absolute capacity}\label{sec:absoluteeq}
\begin{proof}[Proof of the equality case in Theorem~\ref{th:bm}]
Assume $2k<n$ and equality in \eqref{eq:bm} for two convex bodies.
Translate as in Proposition~\ref{prop:contact} and use the notation
$H=\av{h_i}$, $w=h_\theta-H$. For every $0<t<1$,
monotonicity, the inequality proved in Section~\ref{sec:absolutebm}
and \eqref{eq:levels} imply
\begin{align*}
 \HessCap_k(K_\theta(t))^{1/q}
 &\ge\HessCap_k(\av{K_i(t)})^{1/q}
 \ge\av{\HessCap_k(K_i(t))^{1/q}}\\
 &=(1-t)^{-k/q}\av{\HessCap_k(K_i)^{1/q}}
 =\HessCap_k(K_\theta(t))^{1/q}.
\end{align*}
Thus $K_\theta(t)$ and $\av{K_i(t)}$ have equal capacity. If $w>0$ everywhere at this level, put
$\delta=\min_{\Sph}w/(2\max_{\Sph}H)>0$. Then $h_\theta\ge(1+\delta)H$, that is,
$(1+\delta)\av{K_i(t)}\subseteq K_\theta(t)$. Since $\av{K_i(t)}$ contains the common inner ball, its
absolute capacity is positive by \eqref{eq:ball}. As $q>0$,
\[
 \HessCap_k(K_\theta(t))\ge(1+\delta)^q\HessCap_k(\av{K_i(t)})
                      >\HessCap_k(\av{K_i(t)}),
\]
a contradiction. Each level thus has a contact direction, which may depend on $t$.
Apply Proposition~\ref{prop:contact} at a level above all three thresholds
in Lemma~\ref{lem:far}. Restoring the translations, we obtain $K_1=cK_0+b_0$.
Conversely, if $K_1=cK_0+b_0$, then $K_\theta=(1-\theta+\theta c)K_0+\theta b_0$. Translation
invariance and homogeneity of degree $q$ give equality in \eqref{eq:bm}. Moreover, the capacities
determine $c=(\HessCap_k(K_1)/\HessCap_k(K_0))^{1/q}$ uniquely. A nonempty compact set cannot be invariant
under a nonzero translation, so $b_0$ is also unique.
\end{proof}
\begin{corollary}\label{cor:alllayers}
Let $2k<n$. If convex bodies $K_0,K_1$ attain equality in \eqref{eq:bm},
there are $c>0$ and $b_0\in\R^n$,
independent of the level, such that for every $0\le t<1$,
\[
 K_1(t)=cK_0(t)+b_0,\qquad K_\theta(t)=\av{K_i(t)}.
\]
\end{corollary}
\begin{proof}
By the scaling law in Section~\ref{sec:levels}, $u_1(x)=u_0((x-b_0)/c)$. The same argument applies to
$K_\theta$ with dilation factor $1-\theta+\theta c$ and translation vector $\theta b_0$. Taking
sublevel sets proves both identities.
\end{proof}

\begin{remark}
For the cube $K_0=[-1,1]^n$ we have $h_{K_0}(\nu)=\sum_a|\nu_a|$.
The normals with a unique support point are precisely the points of
the sphere in the $2^n$ open orthants. For every such normal shared by
the two bodies, $\{\nu\}\times I_k$ meets the same sphere at $t_f$.
Thus \eqref{eq:similar} fixes the translation in all orthants at once.
\end{remark}

\subsection{Equality for the renormalized radius}\label{sec:renormeq}
\begin{proof}[Proof of the equality case in Theorem~\ref{th:renorm}]
Let $n/2\le k<n$ and assume equality in \eqref{eq:renorm} at a fixed
$\theta\in(0,1)$. Put $r_i=\mathcal R(K_i)$ for $i=0,1$, $s=\av{r_i}$
and $\lambda=\theta r_1/s$. Use the normalization \eqref{eq:unit} for both
$\beta=0$ and $\beta>0$. Since $\mathcal R(K_\theta)=s$, all three
bodies $E_0,E_1,E_\lambda$ have radius one. Translate the two summands
to contain a common ball about the origin, translating the combination
accordingly. By \eqref{eq:levels}, for every $t>0$,
\[
 \mathcal R(E_i(t))=G^{-1}(G(1)+t)=
 \begin{cases} e^t,&\beta=0,\\(1+t)^{1/\beta},&\beta>0,\end{cases}
 \qquad i=0,1,\lambda .
\]
Write this common value as $r(t)$ and set
$S_t=(1-\lambda)E_0(t)+\lambda E_1(t)$. By \eqref{eq:layer} at weight
$\lambda$, monotonicity, and \eqref{eq:renorm} from Section~\ref{sec:radiusbm},
\[
 r(t)=\mathcal R(E_\lambda(t))\ge\mathcal R(S_t)
 \ge (1-\lambda)\mathcal R(E_0(t))+\lambda\mathcal R(E_1(t))=r(t).
\]
If there were no common supporting hyperplane at that level, the
continuous function $h_{E_\lambda(t)}-h_{S_t}$ would have a positive
minimum on the sphere. Since $S_t$ contains the common ball, taking
$\delta=\min(h_{E_\lambda(t)}-h_{S_t})/(2\max h_{S_t})>0$ yields
$(1+\delta)S_t\subset E_\lambda(t)$. Homogeneity would give
$r(t)\ge(1+\delta)r(t)$, a contradiction.

Choose $t$ above the three thresholds of Lemma~\ref{lem:far}. Proposition~\ref{prop:contact} applied
with weight $\lambda$ now gives $E_1=c E_0+b$ after restoring the
translations. Since $\mathcal R(E_1)=\mathcal R(E_0)=1$, homogeneity
forces $c=1$. Thus $K_1=(r_1/r_0)K_0+r_1 b$. Conversely, translation
invariance and homogeneity give equality for every homothetic pair.
\end{proof}

\section*{Acknowledgements}
The authors would like to thank Prof.~Jie Xiao and Prof.~Xu-Jia Wang
for helpful discussions. The initial topic of this paper grew out of
questions that Ning Zhang began to consider during his M.Sc.\ studies
at Memorial University of Newfoundland. Ning Zhang acknowledges support
from the National Natural Science Foundation of China (Grant No.~62535007)
and Huazhong University of Science and Technology (Grant No.~5003011074).
Rubin Zhang acknowledges support from the China Scholarship Council (CSC).
Baocheng Zhu acknowledges support from the National Natural Science
Foundation of China (Grant No.~12371060) and the Science Fund for
Distinguished Young Scholars of Shaanxi Province
(Grant No.~\mbox{2026JC-JCQN-005}).

\section*{Declaration of AI use}
GPT6.3 was used primarily to assist with developing the argument for
the convexity of sublevel sets in Theorem~\ref{th:level}, as well as
with English language polishing. All other proofs were provided by
the authors. The authors carefully reviewed and verified all mathematical
details and take full responsibility for the final manuscript.

\providecommand{\bibliofont}{}
\renewcommand{\bibliofont}{\small}


\begin{thebibliography}{99}
\raggedright
\setlength{\itemsep}{4.5pt plus .5pt minus .3pt}
\interlinepenalty=10000
\bibitem{akman}
M. Akman,
Brunn--Minkowski inequality for $p$-capacity of compact sets,
\href{https://arxiv.org/abs/2610.28421}{\mbox{arXiv:2610.28421}}~(2026).

\bibitem{aghlv}
M. Akman, J. Gong, J. Hineman, J. Lewis and A. Vogel,
\href{https://doi.org/10.1090/memo/1348}{The Brunn--Minkowski inequality and a Minkowski problem for nonlinear capacity},
\emph{Mem. Amer. Math. Soc.} \textbf{275} (2022), no.~1348.

\bibitem{alsv}
M. Akman, J. Lewis, O. Saari and A. Vogel,
\href{https://doi.org/10.1515/acv-2018-0064}{The Brunn--Minkowski inequality and a Minkowski problem for $\mathcal A$-harmonic Green's function}, \emph{Adv. Calc. Var.} \textbf{14} (2021), no.~2, 247--302. 

\bibitem{bls}
C. Bianchini, M. Longinetti and P. Salani,
\href{https://doi.org/10.1512/iumj.2009.58.3539}{Quasiconcave solutions to elliptic problems in convex rings},
\emph{Indiana Univ. Math. J.} \textbf{58} (2009), 1565--1589.

\bibitem{borell83}
C. Borell,
\href{https://doi.org/10.1007/BF01456879}{Capacitary inequalities of the Brunn--Minkowski type},
\emph{Math. Ann.} \textbf{263} (1983), 179--184.

\bibitem{borell}
C. Borell,
\href{https://doi.org/10.24033/asens.1480}{Hitting probabilities of killed Brownian motion; a study on geometric regularity},
\emph{Ann. Sci. \'{E}cole Norm. Sup. (4)} \textbf{17} (1984), 451--467.

\bibitem{cjl}
L. A. Caffarelli, D. Jerison and E. H. Lieb,
\href{https://doi.org/10.1006/aima.1996.0008}{On the case of equality in the Brunn--Minkowski inequality for capacity},
\emph{Adv. Math.} \textbf{117} (1996), 193--207.

\bibitem{ek}
L. Caffarelli and L. Silvestre,
\href{https://doi.org/10.1090/S0002-9939-09-10077-1}{On the Evans--Krylov theorem},
\emph{Proc. Amer. Math. Soc.} \textbf{138} (2010), 263--265.

\bibitem{cc}
A. Colesanti and P. Cuoghi,
\href{https://doi.org/10.1007/s11118-004-1326-7}{The Brunn--Minkowski inequality for the $n$-dimensional logarithmic capacity of convex bodies},
\emph{Potential Anal.} \textbf{22} (2005), 289--304.

\bibitem{cs}
A. Colesanti and P. Salani,
\href{https://doi.org/10.1007/s00208-003-0460-7}{The Brunn--Minkowski inequality for $p$-capacity of convex bodies},
\emph{Math. Ann.} \textbf{327} (2003), 459--479.

\bibitem{cil}
M. G. Crandall, H. Ishii and P.-L. Lions,
\href{https://doi.org/10.1090/S0273-0979-1992-00266-5}{User's guide to viscosity solutions of second order partial differential equations},
\emph{Bull. Amer. Math. Soc. (N.S.)} \textbf{27} (1992), 1--67.

\bibitem{cf}
G. Crasta and I. Fragal\`a,
\href{https://doi.org/10.1016/j.aim.2019.106855}{The Brunn--Minkowski inequality for the principal eigenvalue of fully nonlinear homogeneous elliptic operators},
\emph{Adv. Math.} \textbf{359} (2020), 106855.

\bibitem{csring}
P. Cuoghi and P. Salani,
\href{https://ejde.math.txstate.edu/Volumes/2006/124/cuoghi.pdf}{Convexity of level sets for solutions to nonlinear elliptic problems in convex rings},
\emph{Electron. J. Differential Equations} \textbf{2006} (2006), no.~124, 1--12.

\bibitem{hl}
F. R. Harvey and H. B. Lawson, Jr.,
\href{https://doi.org/10.1002/cpa.21443}
{G{\aa}rding's theory of hyperbolic polynomials},
\emph{Comm. Pure Appl. Math.} \textbf{66} (2013),
no.~7, 1102--1128.

\bibitem{lmqs}
J. Li, X.-N. Ma, G. Qiu and P. Salani,
A Brunn--Minkowski inequality and convexity for the $2$-Hessian eigenvalue in convex domains,
\href{https://arxiv.org/abs/2609.09175}{\mbox{arXiv:2609.09175}}~(2026).

\bibitem{lms}
J. Li, X.-N. Ma and P. Salani,
A Brunn--Minkowski inequality for the Hessian eigenvalue in convex domain,
\href{https://arxiv.org/abs/2606.22847}{\mbox{arXiv:2606.22847}}~(2026).

\bibitem{liu}
D. Liu and S. Shi,
Lewy-type nondegeneracy for gradient-dependent elliptic equations and global gradient diffeomorphisms
on convex rings,
\href{https://arxiv.org/abs/2609.14280}{\mbox{arXiv:2609.14280}}~(2026).

\bibitem{ls}
M. Longinetti and P. Salani,
\href{https://doi.org/10.1016/j.matpur.2007.06.007}{On the Hessian matrix and Minkowski addition of quasiconvex functions},
\emph{J. Math. Pures Appl. (9)} \textbf{88} (2007), 276--292.

\bibitem{lu}
S. Lu and Y.-L. Tsai,
\href{https://doi.org/10.1515/crelle-2025-0091}{Pogorelov type interior $C^2$ estimate for Hessian quotient equation and its application}, \emph{J. Reine Angew. Math.} \textbf{831} (2026), 155--184.

\bibitem{ma}
X.-N. Ma and D. Zhang,
The exterior Dirichlet problem for the homogeneous $k$-Hessian equation,
\href{https://arxiv.org/abs/2207.13504v2}{\mbox{arXiv:2207.13504v2}}~(2024).

\bibitem{salani}
P. Salani,
\href{https://doi.org/10.1016/j.aim.2011.12.009}{Convexity of solutions and Brunn--Minkowski inequalities for Hessian equations in $\mathbb R^3$}, \emph{Adv. Math.} \textbf{229} (2012), no.~3, 1924--1948.

\bibitem{savin}
O. Savin,
\href{https://doi.org/10.1080/03605300500394405}{Small perturbation solutions for elliptic equations},
\emph{Comm. Partial Differential Equations} \textbf{32} (2007), 557--578.

\bibitem{ss}
L. Silvestre and B. Sirakov,
\href{https://doi.org/10.1080/03605302.2013.842249}{Boundary regularity for viscosity solutions of fully nonlinear elliptic equations},
\emph{Comm. Partial Differential Equations} \textbf{39} (2014), 1694--1717.

\bibitem{twx}
G. Tian, Q. Wang and C.-J. Xu,
\href{https://doi.org/10.1007/s11425-016-5135-4}{Local solvability of the $k$-Hessian equations}, \emph{Sci. China Math.} \textbf{59} (2016), 1753--1768.

\bibitem{tw2}
N. S. Trudinger and X.-J. Wang,
\href{https://annals.math.princeton.edu/1999/150-2/p04}{Hessian measures II},
\emph{Ann. of Math.} (2) \textbf{150} (1999), no.~2, 579--604.

\bibitem{tw}
N. S. Trudinger and X.-J. Wang,
\href{https://doi.org/10.1006/jfan.2001.3925}{Hessian measures III},
\emph{J. Funct. Anal.} \textbf{193} (2002), 1--23.

\bibitem{www}
B. Wang, C. Wang and Z. Wang,
Non-convexity of level sets for solutions to $k$-Hessian equations in exterior domains,
\href{https://arxiv.org/abs/2603.28138}{\mbox{arXiv:2603.28138}}~(2026).

\bibitem{wx}
Z. Wang and L. Xiao,
\href{https://doi.org/10.1007/s00209-025-03713-x}{Non-convexity of level sets for $k$-Hessian equations in convex ring}, \emph{Math. Z.} \textbf{310} (2025), no.~1, Paper No.~4, 14 pp.

\bibitem{xiao}
L. Xiao,
Generalized Minkowski inequality via degenerate Hessian equations on exterior domains,
\emph{Indiana Univ. Math. J.} \textbf{75} (2026), no.~5, 1411--1449.
\end{thebibliography}
\end{document}